\documentclass[11pt]{amsart}
\usepackage[T1]{fontenc}
\usepackage[utf8]{inputenc}
\usepackage{lmodern}
\usepackage[margin=1in]{geometry}
\usepackage{amsmath,amssymb,amsthm,mathtools}
\usepackage{xcolor}
\usepackage{tikz-cd}
\usepackage{microtype}
\usepackage{enumitem}
\usepackage[numbers,square]{natbib}
\usepackage[hidelinks]{hyperref}
\newcommand{\doi}[1]{\url{https://doi.org/#1}}
\newcommand{\Q}{\mathbb Q}
\newcommand{\R}{\mathbb R}
\newcommand{\F}{\mathbb F}
\newcommand{\Z}{\mathbb Z}
\newcommand{\C}{\mathbb C}
\newcommand{\et}{\mathrm{\acute et}}
\newcommand{\Gk}{G_k}
\DeclareMathOperator{\Aut}{Aut}
\DeclareMathOperator{\End}{End}
\DeclareMathOperator{\Hom}{Hom}
\DeclareMathOperator{\Jac}{Jac}
\DeclareMathOperator{\Sec}{Sec}
\newtheorem{theorem}{Theorem}[section]
\newtheorem*{theorem*}{Theorem}
\newtheorem{proposition}[theorem]{Proposition}
\newtheorem{lemma}[theorem]{Lemma}
\newtheorem{corollary}[theorem]{Corollary}
\theoremstyle{definition}
\newtheorem{definition}[theorem]{Definition}
\theoremstyle{remark}
\newtheorem{remark}[theorem]{Remark}

\title[Sections over function fields of powers of curves]
  {The section conjecture over\\
   function fields of powers of curves}
\author{Ma Luo}
\address{School of Mathematical Sciences, Key Laboratory of MEA
(Ministry of Education), Shanghai Key Laboratory of PMMP,
East China Normal University, Shanghai, China}
\email{mluo@math.ecnu.edu.cn}
\author{Tatsunari Watanabe}
\address{Mathematics Department, Embry-Riddle Aeronautical University,
Prescott, Arizona, USA}
\email{watanabt@erau.edu}
\thanks{Tatsunari Watanabe is the corresponding author
(\texttt{watanabt@erau.edu}).}
\thanks{The first author is supported in part by Shanghai Pilot Program for
Basic Research and by Science and Technology Commission of Shanghai
Municipality (No.\ 22DZ2229014).}
\date{}

\begin{document}

\begin{abstract}
Let $k$ be a finitely generated extension of $\Q$ with a fixed embedding
into $\R$. Let $X/k$ be a smooth proper geometrically connected curve of
genus $g\geq 2$ with empty real locus at this embedding. If $g$ is even
or the Jacobian of $X$ is simple over $k$, we classify the geometric
conjugacy classes of sections of the arithmetic fundamental group
sequence of $X$ over $k(X^n)$ for every $n\geq 1$. Each section
class arises uniquely from a coordinate projection followed by a
$k$-automorphism of $X$. The same classification holds for the
geometrically pro-$2$ quotient.
\end{abstract}

\maketitle
\setcounter{tocdepth}{1}
\tableofcontents

\section{Introduction}\label{sec:introduction}

Grothendieck's section conjecture predicts that the rational points
of a curve can be recovered from its arithmetic fundamental group.
Let $k$ be a finitely generated extension of $\Q$ and let $X/k$ be a
smooth proper geometrically connected curve of genus $g\geq2$.
Write $\Gk=\operatorname{Gal}(\bar k/k)$ and
$\Delta=\pi_1(X_{\bar k})$. Each $k$-rational point of $X$ determines
a section of the exact sequence
\[
1\longrightarrow\Delta\longrightarrow\pi_1(X)\longrightarrow\Gk
\longrightarrow1
\]
up to conjugation by $\Delta$. Distinct points of $X(k)$ give distinct
section classes. In his 1983 letter to Faltings, Grothendieck
conjectured that there are no others
(see \cite[Conjecture~2 and Remark~3]{StixSections}).

In \cite[Theorems~9.1 and~9.2]{LuoWatanabeGenericPointed} we showed
that for $g\geq3$ and $n\geq1$, the generic $n$-pointed curve of
genus $g$ has exactly the $n$ section classes arising from its
marked points. This led us to ask what happens when we fix the
curve and vary only the marked points.

In this paper we use products of a fixed curve to give examples for
which the section conjecture holds and the set of section classes
is nonempty. For each $g\geq2$, we exhibit a hyperelliptic curve
$X_g/\Q$ of genus $g$ with exactly $2n$ section classes over
$\Q(X_g^n)$ for every $n\geq1$. These arise from the $n$ coordinate
projections and their composites with the hyperelliptic involution
(Theorem~\ref{thm:intro-examples}).

Suppose that $k$ admits an embedding into $\R$, and fix such an embedding. If $X_{\R}(\R)=\varnothing$,
a section over $k$ would induce one over $\R$, contrary to the
real section conjecture \cite[Corollary~3.13]{MochizukiTopics},
\cite[Appendix~A, Theorem~21]{StixPeriodIndex}. Over $k(X)$,
however, the generic point of $X$ gives a rational point and
hence a section.

More generally, for $n\geq1$, the ordered $n$-tuples of pairwise
distinct points of $X$ are parametrized by a dense open subscheme
of $X^n$. Put $K_n=k(X^n)$ and write
\[
\eta_n:\operatorname{Spec}K_n\longrightarrow X^n
\]
for the generic point. For $1\leq i\leq n$, the $i$-th coordinate
projection $\operatorname{pr}_i:X^n\to X$ determines a point
\[
\eta_n^{(i)}\coloneqq \operatorname{pr}_i\circ\eta_n\in X(K_n).
\]
Our first result gives conditions under which the points
$a(\eta_n^{(i)})$, where $1\leq i\leq n$ and $a\in\Aut_k(X)$,
give all the section classes over $K_n$, both for the full
fundamental group and for its geometrically pro-$2$ quotient.

Let $N=\Delta^{(2)}$ be the maximal pro-$2$ quotient of $\Delta$.
For $A=\Delta$ or $N$, let $\Sec_{K_n}(A)$ denote the
set of continuous sections of the arithmetic fundamental group sequence
of $X_{K_n}$ with geometric kernel $A$, up to conjugation by $A$
(Section~\ref{sec:fundamental-groups}).

\begin{theorem}[Function fields of powers of curves]\label{thm:product}
Let $k$ be a finitely generated extension of $\Q$, and let $X/k$ be a smooth proper geometrically connected curve of genus $g\geq 2$. Suppose that there exists an embedding $k\hookrightarrow\R$ for which $X_{\R}(\R)=\varnothing$. Suppose further that either $g$ is even
or $\Jac(X)$ is simple over $k$.
For every $n\geq 1$, the maps
\[
\{1,\ldots,n\}\times\Aut_k(X)
 \longrightarrow X(K_n)
 \longrightarrow \Sec_{K_n}(\Delta)
 \longrightarrow \Sec_{K_n}(N)
\]
are bijections. They send $(i,a)$ to $a(\eta_n^{(i)})$, a rational point to its section
class, and a full section class to its geometrically pro-$2$ image,
respectively.
\end{theorem}

In particular, each set has $n\,|\Aut_k(X)|$ elements. When $g$
is even, we make no assumption on the Jacobian of $X$.

The classification rests on the following rigidity theorem over the
ground field $k$. Write $\pi_1(X)'$ for the quotient of $\pi_1(X)$
by the kernel of $\Delta\to N$, and $\End_{\Gk}$ for continuous
endomorphisms compatible with the projection to $\Gk$. The geometric
kernels $\Delta$ and $N$ act on the respective sets of endomorphisms
by conjugation on their values.

\begin{theorem}[Arithmetic rigidity]\label{thm:intro-rigidity}
Under the hypotheses of Theorem~\ref{thm:product}, the following hold.
\begin{enumerate}[label=\textup{(\roman*)}]
\item Every endomorphism of $\pi_1(X)$ over $\Gk$ is an automorphism,
and every endomorphism of $\pi_1(X)'$ over $\Gk$ is an automorphism.
\item The maps
\[
\Aut_k(X)\xrightarrow{\ a\mapsto[\alpha_a]\ }
\End_{\Gk}(\pi_1(X))/\Delta
\xrightarrow{\ [\theta]\mapsto[\theta']\ }
\End_{\Gk}(\pi_1(X)')/N
\]
are bijections. Here $[\alpha_a]$ is the class of the automorphism
of $\pi_1(X)$ induced by $a$, and $\theta'$ is the endomorphism
of $\pi_1(X)'$ induced by $\theta$.
\end{enumerate}
\end{theorem}

We prove Theorem~\ref{thm:intro-rigidity} in
Section~\ref{sec:rigidity}. In Section~\ref{sec:applications} we
give two applications of Theorem~\ref{thm:product}. The first
gives explicit examples over $\Q$ in every genus.

\begin{theorem}\label{thm:intro-examples}
For $g\geq2$ let $X_g$ be the smooth projective model over $\Q$ of
the curve
\[
y^2=-\sum_{j=0}^{2g+2}\frac{x^j}{j!},
\]
and let $\iota$ be its hyperelliptic involution. Then
$X_g(\R)=\varnothing$, $\Aut_{\Q}(X_g)=\{1,\iota\}$, and for every
$n\geq1$ the curve $X_g$ has exactly $2n$ points over
$\Q(X_g^n)$, namely $\eta_n^{(i)}$ and $\iota(\eta_n^{(i)})$ for
$1\leq i\leq n$, and exactly $2n$ full and $2n$ geometrically
pro-$2$ section classes.
\end{theorem}

We prove Theorem~\ref{thm:intro-examples} in the more precise form
stated in Theorem~\ref{thm:hyperelliptic}. The proof uses a theorem
of Zarhin \cite[Theorem~2.1 and Examples~2.2, part~(2)]{ZarhinHyperellipticJacobians}
to determine the geometric endomorphism ring of $\Jac(X_g)$.
Our second application concerns families through a prescribed
pointed curve. For a smooth projective family
$(\mathcal Y;s_1,\ldots,s_n)\to S$ of $n$-pointed curves over an
integral $k$-variety $S$, denote its generic fiber over $K=k(S)$
by $(Y;y_1,\ldots,y_n)$. For the statement of the following theorem,
write $\Delta=\pi_1(Y_{\bar K})$ and $N=\Delta^{(2)}$.

\begin{theorem}\label{thm:intro-families}
Let $k$ be a finitely generated extension of $\Q$ admitting an embedding into $\R$. Let $g\geq3$ and $n\geq1$. Every smooth projective geometrically
connected $n$-pointed curve $(C;x_1,\ldots,x_n)$ of genus $g$ over
$k$ occurs as a $k$-fiber of such a family with $S$ smooth of
dimension $n+1$. The family can be chosen so that the maps
\[
\{1,\ldots,n\}
\xrightarrow{\ i\mapsto y_i\ } Y(K)
\longrightarrow \Sec_K(\Delta)
\longrightarrow \Sec_K(N)
\]
are bijections.
\end{theorem}

We prove Theorem~\ref{thm:intro-families} in the more precise form
stated in Theorem~\ref{thm:pointed-family}. In the proof we apply
Theorem~\ref{thm:product} to the generic fiber of a family over a
curve. The prescribed fiber has $k$-rational points. We use a
different fiber to obtain a real place at which the generic fiber
has no real points.

\subsection*{Outline of the proof}
We explain how to recover the index $i$ and the automorphism $a$
in Theorem~\ref{thm:product} from a given section over $K_n$.
For the constant family $X\times_k X^n\to X^n$, it follows from
\cite[Proposition~7.1]{LuoWatanabeGenericPointed} that restriction to the generic point
induces a bijection between section classes over $X^n$ and those over $K_n$.
In Section~\ref{sec:descent} we use this bijection to identify a full section class over $K_n$
with the geometric conjugacy class of a homomorphism $\tau:\pi_1(X^n)\to\pi_1(X)$ over $\Gk$.
The same argument applies to the geometrically pro-$2$ quotients.

In our setting, Mochizuki's open Hom theorem \cite[Theorem~A]{MochizukiLocal}
identifies dominant $k$-morphisms $X^n\to X$ with geometric conjugacy classes
of continuous open homomorphisms $\pi_1(X^n)\to\pi_1(X)$ over $\Gk$.
Thus, to recover a morphism from $[\tau]$, it remains to show that $\tau$ has open image.
Following \cite[Section~8.2, Lemma~8.4]{LuoWatanabeGenericPointed}, we restrict
$\tau$ to the diagonal $d:X\to X^n$. The composite $\tau\circ d_*$
is an endomorphism of $\pi_1(X)$ over $\Gk$ and hence an automorphism
by Theorem~\ref{thm:intro-rigidity}\textup{(i)}. It follows that $\tau$ is
surjective and hence open. In Section~\ref{sec:products}
we show that the corresponding morphism has the form $a\circ\operatorname{pr}_i$
and that the given section class is the one associated to
$a(\eta_n^{(i)})$.

In Sections~\ref{sec:real-obstruction} and~\ref{sec:rigidity}
we reduce the proof of Theorem~\ref{thm:intro-rigidity}\textup{(i)}
to showing that each endomorphism in the statement acts invertibly
on $H^1(N,\F_2)$. Since $X_{\R}(\R)=\varnothing$, complex
conjugation acts freely on $X(\C)$. When $g$ is even, the topology
of the quotient surface suffices to prove invertibility.
When $g$ is odd, the argument over $\R$ shows that no power of
the induced map is zero. We then use the simplicity of $\Jac(X)$
over $k$ to show that the square of this map is the identity.

\subsection*{AI disclosure}
We used OpenAI's ChatGPT (GPT-6.3) to help locate references,
review our mathematical arguments, and refine the notation and
exposition. We also developed the examples and arguments in
Section~\ref{sec:applications} through discussions with ChatGPT.

With the assistance of OpenAI's Codex, we used Lean~4.37.0
and Mathlib to formally verify the deductions leading to
Theorems~\ref{thm:product} and~\ref{thm:intro-rigidity}.
Taking Theorem~\ref{thm:product} as an input, we also formally
verified the deductions establishing all the results of
Section~\ref{sec:applications}. In these verifications, we took
established results and the properties of standard geometric
constructions and comparison maps needed in our arguments as explicit
hypotheses. The proofs presented in this paper are independent
of these formal verifications.

We have both carefully worked through and understand all the
arguments presented in this paper. We take full responsibility
for its contents.

\section{Arithmetic fundamental groups and section classes}
\label{sec:fundamental-groups}

This section fixes the groups and the sets that appear in
Theorem~\ref{thm:product}. We describe the arithmetic fundamental
group of $X$ and its geometrically pro-$2$ quotient, express the
corresponding groups of $X_F$ as fiber products over $\Gk$, and
define section classes. We then attach a section class to every
rational point and show how these classes behave under extension
of the field and under automorphisms of $X$.

\subsection{The fundamental exact sequence and its geometrically pro-$2$ quotient}
\label{subsec:fundamental-exact-sequence}

Fix an algebraic closure $\bar k$ of $k$ and a geometric point
$\bar x\in X(\bar k)$. Put $\bar X\coloneqq X_{\bar k}$ and write
$\Gk=\operatorname{Gal}(\bar k/k)$, $\pi_1(X)=\pi_1(X,\bar x)$, and
$\Delta=\pi_1(\bar X,\bar x)$.
Throughout, $\pi_1$ denotes the \'etale fundamental group, and we
suppress the basepoint when it is understood. We take all
homomorphisms of profinite groups to be continuous.
For such a homomorphism $f$, we write $H_1(f)$ and $H^i(f)$ for
the induced maps on continuous homology in degree one and continuous
cohomology in degree $i$, respectively, with coefficients in $\F_2$.

Since $X$ is of finite type and geometrically connected over $k$,
the structure morphism $X\to\operatorname{Spec} k$ gives rise to
the fundamental exact sequence \cite[Expos\'e~IX, Theorem~6.1]{SGA1}
\[
1\longrightarrow\Delta\longrightarrow\pi_1(X)
\xrightarrow{\,p_k\,}\Gk\longrightarrow1.
\]

Let $N=\Delta^{(2)}$ be the maximal pro-$2$ quotient of $\Delta$, and
put $R_2=\ker(\Delta\to N)$. The subgroup $R_2$ is the intersection
of the open normal subgroups of $\Delta$ of $2$-power index. It is
therefore characteristic in $\Delta$ and hence normal in $\pi_1(X)$.
Following \cite[Section~8.2]{LuoWatanabeGenericPointed}, write
$\pi_1(X)'=\pi_1(X)/R_2$ and let $q_k:\pi_1(X)\to\pi_1(X)'$ be the
quotient map. Since $R_2\subseteq\Delta=\ker p_k$,
$p_k$ induces a homomorphism $p_k':\pi_1(X)'\to\Gk$ such that
$p_k'\circ q_k=p_k$. We obtain the commutative diagram with exact rows
\begin{equation}\label{eq:geometrically-pro-two}
\begin{tikzcd}[column sep=1.8em, row sep=1.4em]
1 \arrow[r] & \Delta \arrow[r] \arrow[d,two heads]
  & \pi_1(X) \arrow[r,"p_k"] \arrow[d,two heads,"q_k"']
  & \Gk \arrow[r] \arrow[d,equal] & 1 \\
1 \arrow[r] & N \arrow[r] & \pi_1(X)' \arrow[r,"{p_k'}"]
  & \Gk \arrow[r] & 1 .
\end{tikzcd}
\end{equation}
Throughout the paper, a prime on an arithmetic fundamental group
denotes its geometrically pro-$2$ quotient. We also use a prime
for the corresponding maps.

\subsection{Base change and the fiber-product description}
\label{subsec:base-change}

A section over $K_n=k(X^n)$ takes values in the arithmetic fundamental
group of $X_{K_n}$, whereas the rigidity argument concerns the fixed
curve $X/k$. The following description relates these groups and will
allow us to study a section through its component in $\pi_1(X)$ or
$\pi_1(X)'$.

Let $F/k$ be a field extension and put $X_F=X\times_k F$. Choose an
algebraic closure $\bar F$ of $F$ and a $k$-embedding
$\bar k\hookrightarrow\bar F$. Write $G_F=\operatorname{Gal}(\bar F/F)$
and let $r_{F/k}:G_F\to\Gk$ be the resulting restriction homomorphism.
Let $j:X_F\to X$ be the projection. We denote by $\bar x_F$ the
geometric basepoint of $X_F$ induced by $\bar x$. Via the chosen
embedding $\bar k\hookrightarrow\bar F$, we identify the fiber functors
at $j(\bar x_F)$ and $\bar x$.

For $X_F/F$, write $p_F$, $q_F$, and $p_F'$ for the analogues of the
labeled maps in \eqref{eq:geometrically-pro-two}.

\begin{lemma}\label{lem:base-change-fiber-product}
The maps
\[
\begin{aligned}
(j_*,p_F)\colon \pi_1(X_F)&\longrightarrow\pi_1(X)\times_{\Gk}G_F,\\
(j_*',p_F')\colon \pi_1(X_F)'&\longrightarrow\pi_1(X)'\times_{\Gk}G_F
\end{aligned}
\]
are isomorphisms of profinite groups over $G_F$, where $j_*'$ is the
homomorphism induced by $j_*$ on the geometrically pro-$2$ quotients.
In particular,
\[
j_*'\circ q_F=q_k\circ j_*.
\]
\end{lemma}

\begin{proof}
By functoriality, $p_k\circ j_*=r_{F/k}\circ p_F$, so $(j_*,p_F)$
takes values in the indicated fiber product. It induces the identity
on $G_F$ and the base change homomorphism
\[
\pi_1(X_{\bar F})\longrightarrow\pi_1(X_{\bar k})=\Delta
\]
on the geometric kernels. Since $X_{\bar k}$ is proper and connected,
this homomorphism is an isomorphism by
\cite[Expos\'e~X, Corollary~1.8]{SGA1}. Comparing the fundamental
exact sequence for $X_F/F$ with the pullback of the top row of
\eqref{eq:geometrically-pro-two} along $r_{F/k}$ gives the first
isomorphism.

Consider the map
\[
q_k\times\mathrm{id}_{G_F}:
\pi_1(X)\times_{\Gk}G_F\longrightarrow\pi_1(X)'\times_{\Gk}G_F.
\]
For $(v',\sigma)$ in the target, choose a lift $v$ of $v'$ under
$q_k$. Since $q_k$ is a map over $\Gk$, we have
$p_k(v)=p_k'(v')=r_{F/k}(\sigma)$. Thus $(v,\sigma)$ belongs to
the source, so the map is surjective. Its kernel is $R_2\times\{1\}$.
Under the first isomorphism this subgroup corresponds to the kernel
of the maximal pro-$2$ quotient of $\pi_1(X_{\bar F})$, namely
$\ker q_F$. Passing to the quotients gives the second isomorphism.
\end{proof}

\subsection{Section classes}\label{subsec:section-classes}

By Lemma~\ref{lem:base-change-fiber-product}, we identify $\ker p_F$
with $\Delta$ and $\ker p_F'$ with $N$. Under these identifications,
the restriction of $q_F$ to $\Delta$ is the quotient map $\Delta\to N$.

\begin{definition}\label{def:section-classes}
A \emph{section} of $p_F$ is a homomorphism $s:G_F\to\pi_1(X_F)$
such that $p_F\circ s=\mathrm{id}_{G_F}$. For $\nu\in\Delta$, write
${}^{\nu}s(\sigma)=\nu\,s(\sigma)\,\nu^{-1}$. We call the
$\Delta$-conjugacy class $[s]$ of $s$ a \emph{full section class}
over $F$ and write $\Sec_F(\Delta)$ for the set of such classes.
Similarly, $\Sec_F(N)$ denotes the set of sections of $p_F'$ up to
conjugation by $N$. Its elements are called \emph{geometrically
pro-$2$ section classes} over $F$.
\end{definition}

For $\nu\in\Delta$, let $\bar\nu$ denote its image in $N$.
Since $p_F'\circ q_F=p_F$ and
$q_F\circ{}^\nu s={}^{\bar\nu}(q_F\circ s)$, composition with $q_F$
induces the \emph{reduction map}
\begin{equation}\label{eq:reduction-map}
\Sec_F(\Delta)\longrightarrow\Sec_F(N),
\qquad
[s]\longmapsto[q_F\circ s].
\end{equation}
For $F=K_n$ this is the third map in Theorem~\ref{thm:product}.

In Section~\ref{sec:descent} we shall recover a section $s$ over
$K_n$ from a homomorphism defined on $\pi_1(X^n)$. To do so, we
first describe a section over an arbitrary extension $F/k$ in
terms of its component $t=j_*\circ s$ in $\pi_1(X)$. Recall from
Lemma~\ref{lem:base-change-fiber-product} that the square
\begin{equation}\label{eq:base-change-square}
\begin{tikzcd}[column sep=2.6em, row sep=1.6em]
\pi_1(X_F) \arrow[r,"j_*"] \arrow[d,"p_F"'] &
\pi_1(X) \arrow[d,"p_k"] \\
G_F \arrow[r,"r_{F/k}"'] & \Gk
\end{tikzcd}
\end{equation}
is cartesian.

Write $\Hom_{\Gk}(G_F,\pi_1(X))$ for the set of homomorphisms
$t:G_F\to\pi_1(X)$ satisfying $p_k\circ t=r_{F/k}$. Similarly,
$\Hom_{\Gk}(G_F,\pi_1(X)')$ consists of the homomorphisms
$t':G_F\to\pi_1(X)'$ satisfying $p_k'\circ t'=r_{F/k}$.
The groups $\Delta$ and $N$ act on these sets by conjugation,
respectively.

\begin{lemma}\label{lem:sections-as-homs}
Let $F/k$ be a field extension.
\begin{enumerate}[label=\textup{(\arabic*)}]
\item The assignment $s\mapsto j_*\circ s$ is a bijection from the set
of sections of $p_F$ onto $\Hom_{\Gk}(G_F,\pi_1(X))$. Under the
identification of Lemma~\ref{lem:base-change-fiber-product}, its
inverse sends $t$ to the section $\sigma\mapsto(t(\sigma),\sigma)$.
It commutes with the actions of $\Delta$ and therefore induces a
bijection
\[
\Sec_F(\Delta)\xrightarrow{\ \sim\ }\Hom_{\Gk}(G_F,\pi_1(X))/\Delta.
\]
\item The assignment $s'\mapsto j_*'\circ s'$ is a bijection from the
set of sections of $p_F'$ onto $\Hom_{\Gk}(G_F,\pi_1(X)')$. It
commutes with the actions of $N$ and induces a bijection
\[
\Sec_F(N)\xrightarrow{\ \sim\ }\Hom_{\Gk}(G_F,\pi_1(X)')/N.
\]
\item The assignment $t\mapsto q_k\circ t$ induces a map
$\Hom_{\Gk}(G_F,\pi_1(X))/\Delta\to\Hom_{\Gk}(G_F,\pi_1(X)')/N$,
and under the bijections of \textup{(1)} and \textup{(2)} it
corresponds to the reduction map~\eqref{eq:reduction-map}.
\end{enumerate}
\end{lemma}

\begin{proof}
(1) Under the first isomorphism of
Lemma~\ref{lem:base-change-fiber-product}, $p_F$ is the second
projection. Thus every section $s$ of $p_F$ is of the form
\[
s(\sigma)=(t(\sigma),\sigma),\qquad t=j_*\circ s.
\]
Conversely, a homomorphism $t:G_F\to\pi_1(X)$ defines a section by
this formula precisely when $p_k\circ t=r_{F/k}$. Since conjugation
by an element of $\Delta$ acts only on the first component, the
resulting bijection passes to geometric conjugacy classes.

(2) The same argument applies to the second isomorphism of
Lemma~\ref{lem:base-change-fiber-product}, with $N$ in place of $\Delta$.

(3) By construction,
\[
q_k\circ(j_*\circ s)=j_*'\circ(q_F\circ s).
\]
Thus, under the bijections in \textup{(1)} and \textup{(2)}, the map
$[t]\mapsto[q_k\circ t]$ corresponds to the reduction map
$[s]\mapsto[q_F\circ s]$.
\end{proof}

\subsection{The section class of a rational point}
\label{subsec:point-to-section}

Let $y\in X(F)$. We regard $y$ as a morphism
$\operatorname{Spec}F\to X$ and write $\widetilde y$ for the
unique section of $X_F\to\operatorname{Spec}F$ such that
$j\circ\widetilde y=y$. Let $\bar y\in X_F(\bar F)$ be the
geometric point determined by $\widetilde y$. Then
\[
\widetilde y_*\colon G_F\longrightarrow\pi_1(X_F,\bar y)
\]
is a section of the natural projection to $G_F$.

Since $X_{\bar F}$ is connected, we may choose an \'etale path from
$\bar y$ to the fixed basepoint $\bar x_F$ in
$X_{\bar F}$ \cite[Tag~0BND]{Stacks}. Its image $\gamma$ in $X_F$
is \emph{geometric}, i.e., $p_F(\gamma)=1$. Thus
\[
s_{y,\gamma}:G_F\longrightarrow\pi_1(X_F,\bar x_F),
\qquad
\sigma\longmapsto\gamma\,\widetilde y_*(\sigma)\,\gamma^{-1}
\]
is a section of $p_F$. If $\gamma'$ is another geometric path from
$\bar y$ to $\bar x_F$, then $\nu=\gamma\gamma'^{-1}\in\Delta$ and
$s_{y,\gamma}={}^{\nu}s_{y,\gamma'}$. Hence we obtain a well-defined
map
\[
\kappa_F:X(F)\longrightarrow\Sec_F(\Delta),
\qquad y\longmapsto[s_{y,\gamma}].
\]
Denote its composite with the reduction map~\eqref{eq:reduction-map}
by $\kappa_F':X(F)\to\Sec_F(N)$.

We now describe these maps in terms of
Lemma~\ref{lem:sections-as-homs}. By the identification of
fiber functors in Subsection~\ref{subsec:base-change}, the image
$\tilde\gamma=j_*(\gamma)$ is a geometric path from $j(\bar y)$ to
$\bar x$.

Since $j\circ\widetilde y=y$, functoriality gives the commutative diagram
\[
\begin{tikzcd}[column sep=3em, row sep=1.3em]
G_F \arrow[r,"{\widetilde y_*}"] \arrow[rr,bend left=23,"{s_{y,\gamma}}"]
    \arrow[d,"\mathrm{id}"'] &
\pi_1(X_F,\bar y) \arrow[r,"c_\gamma"] \arrow[d,"j_*"'] &
\pi_1(X_F,\bar x_F) \arrow[r,"p_F"] \arrow[d,"j_*"'] &
G_F \arrow[d,"r_{F/k}"] \\
G_F \arrow[r,"y_*"'] &
\pi_1(X,j(\bar y)) \arrow[r,"c_{\tilde\gamma}"'] &
\pi_1(X,\bar x) \arrow[r,"p_k"'] & \Gk .
\end{tikzcd}
\]
Here $c_\gamma$ and $c_{\tilde\gamma}$ denote conjugation
by the respective paths. Since $s_{y,\gamma}=c_\gamma\circ\widetilde y_*$, we have
\[
t_y\coloneqq j_*\circ s_{y,\gamma}
=c_{\tilde\gamma}\circ y_*,
\qquad p_k\circ t_y=r_{F/k}.
\]
Under the identifications of Lemma~\ref{lem:sections-as-homs}, we
therefore have
\[
\kappa_F(y)=[t_y],
\qquad
\kappa_F'(y)=[q_k\circ t_y].
\]
Replacing $\tilde\gamma$ by another geometric path from $j(\bar y)$
to $\bar x$ conjugates $t_y$ by an element of $\Delta$. Thus both
classes are independent of the choice of path.

The following lemma describes the behavior of these maps under
field extensions and automorphisms of $X$.

\begin{lemma}\label{lem:kummer-functorial}
\begin{enumerate}[label=\textup{(\arabic*)}]
\item Let $k\subseteq F\subseteq L$ be field extensions and choose
compatible embeddings $\bar k\hookrightarrow\bar F\hookrightarrow\bar L$.
Let $r_{L/F}:G_L\to G_F$ be the restriction homomorphism. For
$A=\Delta$ or $N$, precomposition with $r_{L/F}$ induces a map
\[
\operatorname{res}_{L/F}:\Sec_F(A)\longrightarrow\Sec_L(A),
\qquad [t]\longmapsto[t\circ r_{L/F}].
\]
These maps commute with the reduction maps and satisfy
\[
\operatorname{res}_{L/F}(\kappa_F(y))=\kappa_L(y_L),
\qquad
\operatorname{res}_{L/F}(\kappa_F'(y))=\kappa_L'(y_L)
\]
for every $y\in X(F)$ with image $y_L\in X(L)$.

\item Let $a\in\Aut_k(X)$ and choose a geometric path $\delta$ from
$a(\bar x)$ to $\bar x$. Then
\[
\alpha_a=c_\delta\circ a_*
\]
is an automorphism of $\pi_1(X)$ over $\Gk$, well defined up to
postcomposition with conjugation by an element of $\Delta$.
It induces an automorphism $\alpha_a'$ of $\pi_1(X)'$ over $\Gk$
characterized by
\[
q_k\circ\alpha_a=\alpha_a'\circ q_k.
\]
For every $y\in X(F)$, we have
\[
\kappa_F(a(y))=[\alpha_a\circ t_y],
\qquad
\kappa_F'(a(y))=[\alpha_a'\circ q_k\circ t_y].
\]
\end{enumerate}
\end{lemma}

\begin{proof}
(1) Since $r_{F/k}\circ r_{L/F}=r_{L/k}$, precomposition with
$r_{L/F}$ preserves the condition of being over $\Gk$. It commutes
with geometric conjugation and with postcomposition by $q_k$.

Let $\rho:\operatorname{Spec}L\to\operatorname{Spec}F$ be induced by
the inclusion $F\subseteq L$. Then $y_L=y\circ\rho$. The
geometric point of $X$ determined by $y_L$ is obtained from
$j(\bar y)$ by extending scalars from $\bar F$ to $\bar L$. The
embedding $\bar F\hookrightarrow\bar L$ canonically identifies the
corresponding fiber functors. Thus we may use the same geometric
path $\tilde\gamma$ to compute $\kappa_F(y)$ and $\kappa_L(y_L)$.
It follows that
\[
\kappa_L(y_L)
=[c_{\tilde\gamma}\circ(y_L)_*]
=[c_{\tilde\gamma}\circ y_*\circ r_{L/F}]
=[t_y\circ r_{L/F}]
=\operatorname{res}_{L/F}(\kappa_F(y)).
\]
The assertion for $\kappa_F'$ follows by reduction.

(2) Since $a$ is defined over $k$ and $\delta$ is geometric,
$p_k\circ\alpha_a=p_k$. Replacing $\delta$ by another geometric
path $\delta'$ replaces $\alpha_a$ by
$c_{\delta'\delta^{-1}}\circ\alpha_a$, where
$\delta'\delta^{-1}\in\Delta$. Moreover, $\alpha_a$ preserves
$\Delta$ and hence its characteristic subgroup $R_2$, so it induces
an automorphism $\alpha_a'$ of $\pi_1(X)'$ satisfying
$q_k\circ\alpha_a=\alpha_a'\circ q_k$.

Recall that $\tilde\gamma=j_*(\gamma)$ is a geometric path from
$j(\bar y)$ to $\bar x$. Write $a_F$ for the base change of $a$
to $F$. Since $j\circ a_F=a\circ j$, the section corresponding to
$a(y)=a\circ y$ is $a_F\circ\widetilde y$. Its geometric point
maps to $a(j(\bar y))$ in $X$. We may therefore use the composite path
\[
a(j(\bar y))\xrightarrow{\,a_*(\tilde\gamma)\,}a(\bar x)
\xrightarrow{\ \delta\ }\bar x
\]
to compute $\kappa_F(a(y))$. In the commutative diagram below, the composite
along the top row is $t_y$.
\[
\begin{tikzcd}[column sep=3.5em, row sep=1.5em]
G_F \arrow[r,"y_*"] \arrow[d,"\mathrm{id}"'] &
\pi_1(X,j(\bar y)) \arrow[r,"c_{\tilde\gamma}"] \arrow[d,"a_*"'] &
\pi_1(X,\bar x) \arrow[d,"a_*"'] \arrow[dr,"\alpha_a"] & \\
G_F \arrow[r,"(a\circ y)_*"'] &
\pi_1(X,a(j(\bar y))) \arrow[r,"c_{a_*(\tilde\gamma)}"'] &
\pi_1(X,a(\bar x)) \arrow[r,"c_\delta"'] & \pi_1(X,\bar x)
\end{tikzcd}
\]
By our choice of the geometric path $\delta\circ a_*(\tilde\gamma)$,
the composite along the bottom row represents $\kappa_F(a(y))$.
By commutativity, this composite is equal to $\alpha_a\circ t_y$. Hence
\[
\kappa_F(a(y))=[\alpha_a\circ t_y].
\]
Reducing this equality and using $q_k\circ\alpha_a=\alpha_a'\circ q_k$
gives the assertion for $\kappa_F'$.
\end{proof}

\section{The obstruction at a real place}\label{sec:real-obstruction}

To prove Theorem~\ref{thm:intro-rigidity}, we need to show that
every endomorphism of $\pi_1(X)'$ over $\Gk$ restricts to an
automorphism of $N$. By Lemma~\ref{lem:base-change-fiber-product},
this restriction is unchanged by base change to $\R$. We can
therefore use the hypothesis $X_{\R}(\R)=\varnothing$ to study
the action of such endomorphisms on $N$.

Since $X_{\R}(\R)=\varnothing$, complex conjugation acts freely
on $X(\C)$. As it reverses orientation, the quotient is a closed
nonorientable surface (Lemma~\ref{lem:quotient-surface}). We shall identify
$\pi_1(X_{\R})$ with the profinite completion of its topological
fundamental group in such a way that the projection to $G_{\R}$
is induced by the orientation character of the surface.

When $g$ is even, the cup square of the orientation character is
nonzero. We use this to show that every endomorphism of
$\pi_1(X_{\R})'$ over $G_{\R}$ is an automorphism
(Proposition~\ref{prop:real-even-genus}). When $g$ is odd, the
cup square vanishes. To treat this case, we construct a finite
quotient of $\pi_1(X_{\R})'$ which admits no section over
$G_{\R}$. The construction works in every genus
(Proposition~\ref{prop:real-nonsplitting}).

\subsection{The quotient surface at the real place}
\label{subsec:quotient-surface}

Via the fixed embedding $k\hookrightarrow\R$ we regard $\R$ and
$\C$ as extensions of $k$. Put $X_{\R}=X\times_k\R$ and
$X_{\C}=X\times_k\C$. With its analytic topology, $X(\C)$ is a
compact Riemann surface of genus $g$. Let $c$ be the involution
of $X(\C)$ induced by complex conjugation. We write
$\pi_1^{\mathrm{top}}$ for the topological fundamental group and
$\pi_1$ for the \'etale fundamental group.

Let $q:X(\C)\to\Sigma=X(\C)/\langle c\rangle$ be the quotient map.
Choose $t\in\Sigma$ and $\tilde t\in q^{-1}(t)$. Recall that the
orientation character $w:\pi_1^{\mathrm{top}}(\Sigma,t)\to\Z/2$
sends $[\gamma]$ to $0$ if transport along $\gamma$ preserves a
local orientation at $t$ and to $1$ if it reverses it.

\begin{lemma}\label{lem:quotient-surface}
Suppose that $X_{\R}(\R)=\varnothing$.
\begin{enumerate}[label=\textup{(\arabic*)}]
\item The involution $c$ acts on $X(\C)$ freely, and it reverses the
orientation.
\item The surface $\Sigma$ is homeomorphic to the connected sum of
$g+1$ real projective planes, and $q$ is a double covering.
\item The group $\pi_1^{\mathrm{top}}(\Sigma,t)$ has a presentation
\[
\pi_1^{\mathrm{top}}(\Sigma,t)
=\bigl\langle x_1,\ldots,x_{g+1}\bigm|
x_1^2x_2^2\cdots x_{g+1}^2=1\bigr\rangle
\]
with $w(x_i)=1$ for every $i$. The map $q_*$ is injective and
$\ker w=q_*\pi_1^{\mathrm{top}}(X(\C),\tilde t)$.
\end{enumerate}
\end{lemma}

\begin{proof}
The fixed locus of $c$ is $X_{\R}(\R)=\varnothing$, as one sees
in affine coordinates over $\R$. Since $c$ is antiholomorphic, it
reverses orientation. Thus $q$ is the orientation double cover
of the closed surface $\Sigma$, since the two points of each fiber
induce opposite local orientations at their common image. If $\Sigma$ were orientable, its orientation double
cover would be the disjoint union of two copies of $\Sigma$
\cite[Proposition~3.25]{Hatcher}, contradicting the connectedness
of $X(\C)$. A loop in $\Sigma$ lifts to a
loop if and only if it preserves orientation. Thus $q_*$ identifies
$\pi_1^{\mathrm{top}}(X(\C),\tilde t)$ with $\ker w$
\cite[Proposition~1.31]{Hatcher}.

By the classification of closed surfaces, $\Sigma$ is homeomorphic
to the connected sum of $h$ real projective planes for some $h$.
Since $q$ is a double covering, we have
\[
2-h=\chi(\Sigma)=\tfrac12\chi(X(\C))=1-g.
\]
Thus $h=g+1$ \cite[Lemma~1.6 and the proof of Theorem~1.8]{Schaffhauser}.
The standard cell decomposition of $\Sigma$ gives the presentation in
\textup{(3)} \cite[pp.~51--52]{Hatcher}. See also
\cite[Lemma~5.1]{HuismanEquivariant}. Removing an open disk from
the $i$-th real projective plane leaves a M\"obius band whose central
circle represents $x_i$ up to conjugacy. Going once around this circle
reverses the local orientation, so $w(x_i)=1$ for every $i$.
\end{proof}

\subsection{The real fundamental group as a profinite completion}
\label{subsec:real-comparison}

Suppose that $X_{\R}(\R)=\varnothing$. To study endomorphisms over
$G_{\R}$, we need to describe the projection
$p_{\R}:\pi_1(X_{\R})\to G_{\R}$ in terms of the presentation in
Lemma~\ref{lem:quotient-surface}.

Choose an embedding $\bar k\hookrightarrow\C$ extending $k\hookrightarrow\R$.
As in Subsection~\ref{subsec:base-change}, let $\bar x_{\R}$ be the
induced geometric basepoint of $X_{\R}$ and $\bar x_{\C}$ its lift
to $X_{\C}$. We take $\tilde t$ to be the corresponding point of
$X(\C)$ and put $t=q(\tilde t)$. We identify $G_{\R}$ with $\Z/2$
by sending $c$ to $1$.

Let $j_{\C/\R}:X_{\C}\to X_{\R}$ be the projection. We use a hat to denote
profinite completion. In particular,
$\hat w$ denotes the continuous extension of $w$ to
$\widehat{\pi_1^{\mathrm{top}}(\Sigma,t)}$.

\begin{proposition}\label{prop:real-comparison}
There is a commutative diagram of profinite groups with exact rows
\begin{equation}\label{eq:real-comparison}
\begin{tikzcd}[column sep=1.3em, row sep=1.5em]
1 \arrow[r] & \widehat{\pi_1^{\mathrm{top}}(X(\C),\tilde t)}
\arrow[r,"\widehat{q_*}"] \arrow[d,"\sim" sloped] &
\widehat{\pi_1^{\mathrm{top}}(\Sigma,t)} \arrow[r,"\hat w"] \arrow[d,"\Phi"] &
\Z/2 \arrow[r] \arrow[d,equal] & 1 \\
1 \arrow[r] & \pi_1(X_{\C},\bar x_{\C}) \arrow[r,"{(j_{\C/\R})_*}"'] &
\pi_1(X_{\R},\bar x_{\R}) \arrow[r,"p_{\R}"'] & G_{\R} \arrow[r] & 1
\end{tikzcd}
\end{equation}
in which the vertical maps are isomorphisms. The left vertical
map is the Riemann existence isomorphism
\cite[Expos\'e~XII, Corollary~5.2]{SGA1}.
\end{proposition}

\begin{proof}
By Lemma~\ref{lem:quotient-surface}, $q$ is the orientation double
cover of $\Sigma$. Since $G_{\R}$ is finite, the exact sequence
associated to $q$ remains exact upon profinite completion, giving
the top row of~\eqref{eq:real-comparison}.

By equivariant Riemann existence \cite[Appendix~A.2, p.~191]{BenoistWittenbergTight},
finite \'etale covers $f:Y\to X_{\R}$ correspond to $G_{\R}$-equivariant
finite covers $f(\C):Y(\C)\to X(\C)$. Since $c$ acts freely, taking
quotients gives an equivalence with the category of finite covers of
$\Sigma$ \cite[Example~2.19]{Schaffhauser}. The cover of $\Sigma$
corresponding to $f$ is the right vertical map in the cartesian square
\[
\begin{tikzcd}[column sep=2.6em, row sep=1.6em]
Y(\C) \arrow[r,"{y\mapsto [y]}"] \arrow[d,"{f(\C)}"'] &
Y(\C)/G_{\R} \arrow[d,"{[y]\mapsto q(f(y))}"] \\
X(\C) \arrow[r,"q"'] & \Sigma .
\end{tikzcd}
\]
Since the square is cartesian and $q(\tilde t)=t$, the quotient map
$y\mapsto [y]$ identifies the fiber of $f(\C)$ over $\tilde t$ with the
fiber of $Y(\C)/G_{\R}\to\Sigma$ over $t$. This identification is natural
in $Y$ and hence induces $\Phi$.
By the same cartesian square, pulling back $Y(\C)/G_{\R}\to\Sigma$
along $q$ recovers $f(\C)$. Since $f(\C)$ is the analytification of
the pullback of $f$ along $j_{\C/\R}$, the left square of
\eqref{eq:real-comparison} commutes.
By exactness, $\Phi$ induces $\Z/2\xrightarrow{\sim}G_{\R}$ on the quotients.
This map must send $1$ to $c$, so the right square commutes.
\end{proof}

\subsection{The pro-$2$ completion and the orientation class}
\label{subsec:real-pro-two}

Let $D$ be the pro-$2$ completion of $\pi_1^{\mathrm{top}}(\Sigma,t)$,
and let $w':D\to\Z/2$ be the character induced by $w$.
Recall that $q_{\R}:\pi_1(X_{\R})\to\pi_1(X_{\R})'$ maps the
geometric kernel $\pi_1(X_{\C})$ onto its maximal pro-$2$ quotient
$N$. Since $G_{\R}$ has order two, $\pi_1(X_{\R})'$
is in fact the maximal pro-$2$ quotient of $\pi_1(X_{\R})$ itself.
Thus Proposition~\ref{prop:real-comparison} identifies $\pi_1(X_{\R})'$
with $D$ over $G_{\R}$. We can then use the presentation in
Lemma~\ref{lem:quotient-surface} to compute the cup square of the
orientation class.

\begin{lemma}\label{lem:real-pro-two-completion}
The isomorphism $\Phi$ induces a commutative diagram
\begin{equation}\label{eq:real-pro-two-square}
\begin{tikzcd}[column sep=2.6em, row sep=1.6em]
\widehat{\pi_1^{\mathrm{top}}(\Sigma,t)}
\arrow[r,"\Phi"] \arrow[d,two heads] &
\pi_1(X_{\R},\bar x_{\R}) \arrow[d,two heads,"q_{\R}"] \\
D \arrow[r,"\sim"'] & \pi_1(X_{\R})'
\end{tikzcd}
\end{equation}
in which the left vertical map is the natural quotient map.
Under the bottom isomorphism, $p_{\R}'$ corresponds to $w'$ and
$N$ to $\ker w'$.
\end{lemma}

\begin{proof}
Since $G_{\R}$ has order two and $N$ is pro-$2$, the group
$\pi_1(X_{\R})'$ is pro-$2$. Let $h$ be a homomorphism from
$\pi_1(X_{\R})$ to a finite $2$-group. Its restriction to
$\pi_1(X_{\C})$ factors through $N$. Since
\[
\ker q_{\R}=\ker\bigl(\pi_1(X_{\C})\to N\bigr),
\]
we have $\ker q_{\R}\subseteq\ker h$. Thus every such $h$ factors
through $q_{\R}$, proving that $q_{\R}$ is the maximal pro-$2$
quotient map.

Passing to maximal pro-$2$ quotients in $\Phi$ gives~\eqref{eq:real-pro-two-square}.
Since $\hat w$ induces $w'$ on $D$ and $p_{\R}=p_{\R}'\circ q_{\R}$,
the right square of~\eqref{eq:real-comparison} descends to the
right square below.
\[
\begin{tikzcd}[column sep=2em, row sep=1.25em]
1 \arrow[r] & \ker w' \arrow[r] \arrow[d,"\sim" sloped] &
D \arrow[r,"w'"] \arrow[d,"\sim" sloped] &
\Z/2 \arrow[r] \arrow[d,equal] & 1 \\
1 \arrow[r] & N \arrow[r] & \pi_1(X_{\R})' \arrow[r,"p_{\R}'"'] &
G_{\R} \arrow[r] & 1 .
\end{tikzcd}
\]
The middle isomorphism is the one in~\eqref{eq:real-pro-two-square}.
Taking kernels gives the left square.
\end{proof}

By Lemma~\ref{lem:quotient-surface}\textup{(3)} and the universal
property of pro-$2$ completion, $D$ has the pro-$2$ presentation
\begin{equation}\label{eq:pro-two-presentation}
D=\bigl\langle x_1,\ldots,x_{g+1}\bigm|\rho=1\bigr\rangle_{\text{pro-}2},
\qquad \rho=x_1^2\cdots x_{g+1}^2.
\end{equation}
Denote by $[x_j]$ the image of $x_j$ in
$H_1(D,\F_2)=D^{\mathrm{ab}}/2D^{\mathrm{ab}}$.
After abelianization and reduction modulo $2$, the defining relation
in~\eqref{eq:pro-two-presentation} becomes $2\sum_{j=1}^{g+1}[x_j]=0$,
which is automatic over $\F_2$. Thus $[x_1],\ldots,[x_{g+1}]$ form
a basis of $H_1(D,\F_2)$. Let $\chi_1,\ldots,\chi_{g+1}$ be the dual
basis of $H^1(D,\F_2)$, so that $\chi_i([x_j])=\delta_{ij}$.

Put
\begin{equation}\label{eq:orientation-class}
\chi_{w'}\coloneqq\sum_{i=1}^{g+1}\chi_i\in H^1(D,\F_2).
\end{equation}
By Lemma~\ref{lem:quotient-surface}\textup{(3)}, we have
$\chi_{w'}([x_j])=1=w'(x_j)$ for every $j$. Thus $\chi_{w'}$ is
the linear form on $H_1(D,\F_2)$ induced by the orientation character
$w':D\to\Z/2=\F_2$.

Since the images of any set of topological generators of $D$ span
$H_1(D,\F_2)$, the presentation~\eqref{eq:pro-two-presentation} is
minimal. As it has a single nontrivial defining relation,
$H^2(D,\F_2)$ is one-dimensional \cite[\S1.4]{LabuteDemushkin}.
Denote its unique nonzero element by $\Omega$.

To compute the cup product pairing, we use the identification of
$H^2(D,\F_2)$ with $\F_2$ determined by $\rho$. Let $\mathcal F$
be the free pro-$2$ group on $x_1,\ldots,x_{g+1}$ and $\mathcal R$
the closed normal subgroup generated by $\rho$.
Since~\eqref{eq:pro-two-presentation} is minimal, transgression
associated to the exact sequence
\[
1\longrightarrow\mathcal R\longrightarrow\mathcal F
\longrightarrow D\longrightarrow1
\]
induces an isomorphism \cite[\S1.4]{LabuteDemushkin}
\[
\operatorname{tg}\colon H^1(\mathcal R,\F_2)^{\mathcal F}
\xrightarrow{\sim} H^2(D,\F_2).
\]
Denote by $[\rho]_{\mathcal R}$ the class of $\rho$ in $H_1(\mathcal R,\F_2)$.
For $\alpha\in H^2(D,\F_2)$, we regard $\operatorname{tg}^{-1}(\alpha)$
as a continuous $\mathcal F$-invariant linear form on this space.
Since $[\rho^{-1}]_{\mathcal R}=[\rho]_{\mathcal R}$, Labute's map
\cite[p.~113]{LabuteDemushkin} is given by
\[
\bar\rho\colon H^2(D,\F_2)\longrightarrow\F_2,\qquad
\alpha\longmapsto\operatorname{tg}^{-1}(\alpha)([\rho]_{\mathcal R}).
\]
Since the conjugates of $\rho$ in $\mathcal F$ topologically generate
$\mathcal R$, each such linear form is determined by its value at
$[\rho]_{\mathcal R}$. Thus $\bar\rho(\alpha)=0$ implies that
$\operatorname{tg}^{-1}(\alpha)=0$, and hence $\alpha=0$.
As $H^2(D,\F_2)$ is one-dimensional, $\bar\rho$ is an isomorphism.
In particular, $\bar\rho(\Omega)=1$, so $[\rho]_{\mathcal R}\ne0$.

The map on homology induced by the inclusion $\mathcal R\hookrightarrow
\mathcal F$ sends $[\rho]_{\mathcal R}$ to
$[\rho]_{\mathcal F}=2\sum_{j=1}^{g+1}[x_j]_{\mathcal F}=0$ in
$H_1(\mathcal F,\F_2)$. Since none of the $x_j$ belongs to $\mathcal R$,
this calculation does not apply in $H_1(\mathcal R,\F_2)$.

\begin{lemma}\label{lem:real-cup}
For $1\leq i,j\leq g+1$, we have
\[
\chi_i\smile\chi_j=\delta_{ij}\Omega.
\]
In particular, the cup product pairing on $H^1(D,\F_2)$ is perfect.
Moreover,
\[
\chi_{w'}\smile\chi_{w'}=(g+1)\Omega,
\]
so the cup square of $\chi_{w'}$ is nonzero if and only if $g$ is even.
\end{lemma}

\begin{proof}
Applying Labute's cup product formula \cite[Proposition~3]{LabuteDemushkin}
to $\rho=x_1^2\cdots x_{g+1}^2$, we obtain
\[
\bar\rho(\chi_i\smile\chi_j)=\delta_{ij}.
\]
Indeed, each $x_i^2$ gives $1$ in the $i$th diagonal entry, and the
off-diagonal entries vanish since $\rho$ has no commutator terms.
As $\bar\rho(\Omega)=1$, it follows that
\[
\chi_i\smile\chi_j=\delta_{ij}\Omega.
\]
The matrix of the pairing is therefore the identity. By~\eqref{eq:orientation-class},
we have
\[
\chi_{w'}\smile\chi_{w'}=\sum_{i=1}^{g+1}\chi_i\smile\chi_i=(g+1)\Omega.\qedhere
\]
\end{proof}

In even genus, the nonvanishing of the cup square of the orientation
class has the following consequence.

\begin{proposition}\label{prop:real-even-genus}
Suppose that $X_{\R}(\R)=\varnothing$ and that $g$ is even.
Every endomorphism of $\pi_1(X_{\R})'$ over $G_{\R}$ is an
automorphism and restricts to an automorphism of $N$.
\end{proposition}

\begin{proof}
By Lemma~\ref{lem:real-pro-two-completion}, we may identify
$p_{\R}'$ with $w':D\to\Z/2$ and $N$ with $\ker w'$.

Let $\psi$ be an endomorphism of $D$ satisfying $w'\circ\psi=w'$.
Then $H^1(\psi)\chi_{w'}=\chi_{w'}$. Since $g$ is even,
Lemma~\ref{lem:real-cup} gives
\[
H^2(\psi)(\Omega)=H^2(\psi)\bigl(\chi_{w'}\smile\chi_{w'}\bigr)
=H^1(\psi)\chi_{w'}\smile H^1(\psi)\chi_{w'}
=\Omega.
\]

Let $0\ne\chi\in H^1(D,\F_2)$. Since the cup product pairing is
perfect, there exists $\chi'\in H^1(D,\F_2)$ such that
$\chi\smile\chi'\ne0$. As $\Omega$ is the unique nonzero element
of $H^2(D,\F_2)$, we have $\chi\smile\chi'=\Omega$. Thus
\[
H^1(\psi)\chi\smile H^1(\psi)\chi'=H^2(\psi)(\Omega)=\Omega\ne0.
\]
In particular, $H^1(\psi)\chi\ne0$. It follows that $H^1(\psi)$ is
injective and hence bijective on the finite-dimensional space
$H^1(D,\F_2)$. Since $H^2(\psi)(\Omega)=\Omega$, the map $H^2(\psi)$
is also injective. It follows from \cite[Proposition~1.6.15]{NSW}
that $\psi$ is an automorphism of the pro-$2$ group $D$.
Finally, $w'\circ\psi=w'$ implies that $\psi(\ker w')=\ker w'$.
\end{proof}

\subsection{A nonsplit finite quotient in every genus}
\label{subsec:finite-witness}

The proof of Proposition~\ref{prop:real-even-genus} relies on the
nonvanishing of the cup square of $\chi_{w'}$. When $g$ is odd,
this square vanishes by Lemma~\ref{lem:real-cup}. We therefore
seek another way to use the absence of real points.

In this subsection we shall construct a finite quotient of
$\pi_1(X_{\R})'$ over $G_{\R}$ which admits no section. The
construction works in every genus. In Section~\ref{sec:rigidity}
we shall use this quotient to constrain the action of arithmetic
endomorphisms on $H_1(N,\F_2)$. In odd genus, this will be the
key contribution of the real place to the proof of arithmetic
rigidity.

By Lemma~\ref{lem:real-pro-two-completion}, we may
identify $p_{\R}'$ with $w':D\to\Z/2$ and $N$ with $\ker w'$.

We use the convention $[a,b]=aba^{-1}b^{-1}$. Recall that a group $G$
has nilpotency class at most $2$ if and only if all its commutators
are central, or equivalently, $[[G,G],G]=1$.
To show that squares are central in the quotient of $N$ constructed
below, we shall use the following standard identities
(see \cite[0.2(i), (iii)]{DDMS} and
\cite[5.3.5 and its proof]{RobinsonGroups}).

\begin{lemma}\label{lem:class-two-powers}
Let $a$ and $b$ be elements of a group of nilpotency class at
most $2$. For every integer $n\geq 1$, we have
\[
[b^n,a]=[b,a]^n,\qquad (ab)^n=a^nb^n[b,a]^{\binom{n}{2}}.
\]
\end{lemma}

\begin{proof}
Since $b^na=[b^n,a]ab^n=ab^n[b^n,a]$, the first identity is
equivalent to
\[
b^na=ab^n[b,a]^n.
\]
For $n=1$ this is $ba=[b,a]ab=ab[b,a]$. If the formula holds
for $n$, then, using the centrality of $[b,a]$, we obtain
\[
b^{n+1}a=b(ab^n[b,a]^n)=ab[b,a]b^n[b,a]^n=ab^{n+1}[b,a]^{n+1}.
\]

The second identity holds for $n=1$. Assuming it for $n$ and
using the formula above to move $a$ past $b^n$, we get
\[
\begin{aligned}
(ab)^{n+1}
&=a^nb^n[b,a]^{\binom{n}{2}}ab\\
&=a^n(b^na)b[b,a]^{\binom{n}{2}}\\
&=a^n(ab^n[b,a]^n)b[b,a]^{\binom{n}{2}}\\
&=a^{n+1}b^{n+1}[b,a]^{\binom{n}{2}+n}.
\end{aligned}
\]
This proves the second identity since
$\binom{n}{2}+n=\binom{n+1}{2}$.
\end{proof}

An \emph{elementary abelian $2$-group} is an abelian group of
exponent dividing $2$. For a topologically finitely generated
pro-$2$ group $M$, the quotient
\[
H_1(M,\F_2)=M^{\mathrm{ab}}/2M^{\mathrm{ab}}
\]
is the \emph{maximal elementary abelian $2$-quotient} of $M$.

\begin{lemma}\label{lem:class-two-quotient}
Let $M$ be a topologically finitely generated pro-$2$ group and
let $R_4(M)$ be the closed normal subgroup of $M$ generated by
the elements
\[
z^4,\qquad [[u,v],z],\qquad u,v,z\in M.
\]
Put $\bar M=M/R_4(M)$. Then the following hold.
\begin{enumerate}[label=\textup{(\arabic*)}]
\item Every endomorphism of $M$ maps $R_4(M)$ into itself.
The group $\bar M$ is the largest quotient of $M$ of nilpotency
class at most $2$ and exponent dividing $4$.
\item The group $\bar M$ is finite.
\item The subgroup $W(\bar M)=\bar M^2[\bar M,\bar M]$ is central
of exponent dividing $2$, and $\bar M/W(\bar M)$ is the maximal
elementary abelian $2$-quotient of $\bar M$.
\end{enumerate}
\end{lemma}

\begin{proof}
(1) Every endomorphism of $M$ maps fourth powers to fourth powers
and triple commutators to triple commutators, so it maps $R_4(M)$
into itself. Let $M_0$ be a closed normal subgroup of $M$.
Then $M/M_0$ has nilpotency class at most $2$ and exponent
dividing $4$ if and only if $M_0$ contains all triple commutators
and fourth powers of $M$, or equivalently, if and only if
$R_4(M)\subseteq M_0$. This proves the second assertion.

(2) Let $y_1,\ldots,y_d$ be topological generators of $\bar M$.
For all $u,v,z\in M$, we have $[[u,v],z]\in R_4(M)$ and hence
$[[\bar u,\bar v],\bar z]=1$.
Since all commutators in $\bar M$ are central, the closed subgroup
\[
C=\overline{\langle [y_i,y_j]\mid 1\leq i,j\leq d\rangle}
\]
is normal in $\bar M$. The quotient $\bar M/C$ is abelian since
it is topologically generated by the commuting images of the $y_i$.
Hence
\[
[\bar M,\bar M]\subseteq C.
\]
The reverse inclusion holds by definition, so $C=[\bar M,\bar M]$.
Thus both $[\bar M,\bar M]$ and $\bar M^{\mathrm{ab}}$ are
topologically finitely generated abelian groups. Since $\bar M$
has exponent dividing $4$, so do these groups, and hence both
are finite. It follows that $\bar M$ is finite.

(3) For $u,v\in M$, let $\bar u,\bar v$ be their images in $\bar M$.
By (1), $\bar M$ has nilpotency class at most $2$ and exponent
dividing $4$. Applying Lemma~\ref{lem:class-two-powers} with $n=4$,
we obtain
\[
1=(\bar u\bar v)^4=\bar u^4\bar v^4[\bar v,\bar u]^6
=[\bar v,\bar u]^6.
\]
As $[\bar v,\bar u]^4=1$, it follows that $[\bar v,\bar u]^2=1$.
Interchanging $\bar u$ and $\bar v$ and applying the first identity
of Lemma~\ref{lem:class-two-powers} with $n=2$, we get
\[
[\bar u^2,\bar v]=[\bar u,\bar v]^2=1.
\]
Thus squares and commutators in $\bar M$ are central of order
dividing $2$.

Let $\mathrm{ab}\colon\bar M\to\bar M^{\mathrm{ab}}$ denote the
abelianization map. Recall that the natural projection onto
$H_1(\bar M,\F_2)$ is the composite
\[
\bar M\xrightarrow{\mathrm{ab}}\bar M^{\mathrm{ab}}
\xrightarrow{\bmod\,2}
\bar M^{\mathrm{ab}}/2\bar M^{\mathrm{ab}}=H_1(\bar M,\F_2).
\]
Since $\mathrm{ab}$ is surjective and
$\mathrm{ab}(\bar u^2)=2\mathrm{ab}(\bar u)$ for every
$\bar u\in\bar M$, we have
\[
\mathrm{ab}(\bar M^2)=2\bar M^{\mathrm{ab}}.
\]
If $\bar u$ lies in the kernel of the composite, then
$\mathrm{ab}(\bar u)\in 2\bar M^{\mathrm{ab}}$. Thus there exists
$\bar v\in\bar M$ such that
\[
\mathrm{ab}(\bar u)=2\mathrm{ab}(\bar v)=\mathrm{ab}(\bar v^2).
\]
Hence $\bar v^{-2}\bar u\in\ker(\mathrm{ab})=[\bar M,\bar M]$,
so $\bar u\in\bar M^2[\bar M,\bar M]$. Conversely, the composite
kills all squares and commutators. Thus
\[
\ker\bigl(\bar M\to H_1(\bar M,\F_2)\bigr)=W(\bar M).\qedhere
\]
\end{proof}

In Lemma~\ref{lem:class-two-quotient}\textup{(3)}, $W(\bar M)$ is the
Frattini subgroup of $\bar M$ \cite[Proposition~1.13]{DDMS}. For this description of $\bar M$
as a central extension of elementary abelian $2$-groups, see
\cite[Definition~1.1 and Lemma~1.2]{MinacSmithWitt}.

Since $N=\ker w'$ has index $2$ in the topologically finitely
generated pro-$2$ group $D$, it is also topologically finitely
generated. Put
\[
R_4=R_4(N),\qquad Q=N/R_4.
\]
By Lemma~\ref{lem:class-two-quotient}\textup{(1)}, $R_4$ is
characteristic in $N$ and hence normal in $D$.
Since $R_4\subseteq\ker w'$, the homomorphism $w'$ induces a
surjection
\[
\bar w\colon E\coloneqq D/R_4\longrightarrow\Z/2,
\qquad xR_4\longmapsto w'(x),
\]
whose kernel is $N/R_4=Q$. Thus we obtain a commutative diagram
with exact rows
\begin{equation}\label{eq:witness-ladder}
\begin{tikzcd}[column sep=1.8em, row sep=1.5em]
1 \arrow[r] & N \arrow[r] \arrow[d,two heads] &
D \arrow[r,"w'"] \arrow[d,two heads] &
\Z/2 \arrow[r] \arrow[d,equal] & 1 \\
1 \arrow[r] & Q \arrow[r] &
E \arrow[r,"\bar w"'] & \Z/2 \arrow[r] & 1.
\end{tikzcd}
\end{equation}
Here the first two vertical maps are the natural quotient maps.
By Lemma~\ref{lem:class-two-quotient}\textup{(2)}, $Q$ is finite,
and hence so is $E$.

A section of $\bar w$ is determined by the image of $1\in\Z/2$.
Writing this image as $xR_4$ for some $x\in D$, we must have
\[
x^2\in R_4,\qquad w'(x)=1.
\]
Since $w'(x)=\chi_{w'}([x])$ by~\eqref{eq:orientation-class},
the second condition implies that $[x]\ne 0$ in $H_1(D,\F_2)$.
Thus it suffices to show that the first condition forces $[x]=0$.
The following lemma can also be deduced from Lemma~\ref{lem:real-cup}
and the comparison of the kernels of inflation maps due to Chebolu,
Efrat, and Min\'a\v{c} \cite[Lemma~5.5]{CheboluEfratMinac}.
We give a direct proof using the quaternion group $Q_8$.

\begin{lemma}\label{lem:witness-group}
Let $x\in D$. If $x^2\in R_4$, then $[x]=0$ in $H_1(D,\F_2)$.
\end{lemma}

\begin{proof}
Let $Q_8=\{\pm1,\pm\mathbf i,\pm\mathbf j,\pm\mathbf k\}$ be the
quaternion group of order eight. Recall that
\[
\mathbf i^2=\mathbf j^2=\mathbf k^2=-1,\qquad
[Q_8,Q_8]=\{\pm1\}.
\]
In particular, $Q_8$ has nilpotency class two and exponent four.

For distinct $r,s\in\{1,\ldots,g+1\}$, consider the assignment
\[
x_r\longmapsto\mathbf i,\qquad x_s\longmapsto\mathbf j,\qquad
x_\ell\longmapsto1\quad(\ell\ne r,s).
\]
Since $\mathbf i^2\mathbf j^2=1$, this assignment respects the
defining relation in~\eqref{eq:pro-two-presentation} and hence
induces a continuous homomorphism
\[
\varphi_{rs}:D\longrightarrow Q_8.
\]
By Lemma~\ref{lem:class-two-quotient}\textup{(1)}, the restriction
of $\varphi_{rs}$ to $N$ factors through $Q$. In particular,
$R_4\subseteq\ker\varphi_{rs}$.

Since $[Q_8,Q_8]=\{\pm1\}$, the abelianization
$Q_8^{\mathrm{ab}}$ is an elementary abelian $2$-group of order
four. We identify it with $\F_2^2$ by sending the images of
$\mathbf i$ and $\mathbf j$ to $(1,0)$ and $(0,1)$, respectively.
By the definition of the characters $\chi_r$ and $\chi_s$, we
have a commutative diagram
\[
\begin{tikzcd}[column sep=3em, row sep=1.6em]
D \arrow[r,"\varphi_{rs}"] \arrow[d,two heads] &
Q_8 \arrow[d,two heads] \\
H_1(D,\F_2) \arrow[r,"{(\chi_r,\chi_s)}"'] & \F_2^2,
\end{tikzcd}
\]
where the vertical maps are the natural quotient maps.

Suppose that $x^2\in R_4$. Then
\[
\varphi_{rs}(x)^2=\varphi_{rs}(x^2)=1.
\]
Since the only elements of $Q_8$ whose squares are $1$ are $\pm1$,
the image of $\varphi_{rs}(x)$ in $Q_8^{\mathrm{ab}}$ is zero.
The diagram therefore gives
\[
\chi_r([x])=\chi_s([x])=0.
\]
Since $r$ and $s$ are arbitrary, we have $\chi_j([x])=0$ for
each $1\leq j\leq g+1$. As the $\chi_j$ form the basis dual
to the $[x_j]$, we have
\[
[x]=\sum_{j=1}^{g+1}\chi_j([x])[x_j]=0.\qedhere
\]
\end{proof}

We now use Lemma~\ref{lem:witness-group} to show that complex
conjugation has no lift of order two to $E$.

\begin{proposition}\label{prop:real-nonsplitting}
Suppose that $X_{\R}(\R)=\varnothing$, with $g\geq2$ arbitrary.
Then the bottom row of~\eqref{eq:witness-ladder} does not split.
Consequently, neither
\[
\pi_1(X_{\R})'\longrightarrow G_{\R}
\quad\text{nor}\quad
\pi_1(X_{\R})\longrightarrow G_{\R}
\]
admits a section.
\end{proposition}

\begin{proof}
Suppose that $\bar w$ admits a section $s$. By
Lemma~\ref{lem:real-pro-two-completion} and~\eqref{eq:witness-ladder},
the squares below commute.
\[
\begin{tikzcd}[column sep=3.8em, row sep=1.8em]
\pi_1(X_{\R}) \arrow[r,two heads,"q_{\R}"] \arrow[d,"p_{\R}"'] &
\pi_1(X_{\R})' \arrow[r,"\sim"] \arrow[d,"p_{\R}'"'] &
D \arrow[r,two heads,"{x\mapsto xR_4}"] \arrow[d,"w'"'] &
E \arrow[d,"\bar w"'] \\
G_{\R} \arrow[r,equal] & G_{\R} \arrow[r,"{c\mapsto 1}"'] &
\Z/2 \arrow[r,equal] & \Z/2 \arrow[u,bend right=45,"s"']
\end{tikzcd}
\]
Choose $x\in D$ such that $s(1)=xR_4$. Since $s$ is a
homomorphism, we have
\[
x^2R_4=s(1)^2=s(0)=R_4.
\]
Thus $x^2\in R_4$, and Lemma~\ref{lem:witness-group} gives
$[x]=0$. Since $\bar w\circ s=\mathrm{id}$, the rightmost
square and~\eqref{eq:orientation-class} give the contradiction
\[
1=\bar w(s(1))=w'(x)=\chi_{w'}([x])=0.
\]

Under the identification $G_{\R}=\Z/2$, a section of either
$p_{\R}$ or $p_{\R}'$ would give a section of $\bar w$ by
composition with the maps in the top row.
\end{proof}

\begin{remark}\label{rem:witness}
For the full profinite group, the nonexistence of a section
follows from the real section conjecture
\cite[Corollary~3.13]{MochizukiTopics},
\cite[Appendix~A, Theorem~21]{StixPeriodIndex}. For the
geometrically pro-$2$ group it also follows from P\'al's theorem
with prime set $\{2\}$ \cite[Theorem~1.3 and Example~5.8]{PalReal}.
Proposition~\ref{prop:real-nonsplitting} shows that the extension
remains nonsplit after passage to the finite quotient $E$.
We shall use this fact in Section~\ref{sec:rigidity} to prove
rigidity in odd genus, where the argument of
Proposition~\ref{prop:real-even-genus} does not apply.
\end{remark}

\section{Rigidity of arithmetic endomorphisms}\label{sec:rigidity}

We prove Theorem~\ref{thm:intro-rigidity}. Let $\theta$ be an
endomorphism of $\pi_1(X)$ over $\Gk$. As we show below, $\theta$
induces an endomorphism $\theta'$ of $\pi_1(X)'$ over $\Gk$
characterized by $q_k\circ\theta=\theta'\circ q_k$.

We first show that every endomorphism of $\pi_1(X)'$ over $\Gk$
restricts to an automorphism of $N$.
In even genus this follows from Proposition~\ref{prop:real-even-genus}
by base change to $\R$. In odd genus we use the nonsplit finite
quotient of Subsection~\ref{subsec:finite-witness} to rule out a
nilpotent action on $H_1(N,\F_2)$. Assuming that the Jacobian
of $X$ is simple over $k$, we then show that the square of
the induced map on $H^1(N,\F_2)$ is the identity.

We then apply this result to $\theta'$ and use the inflation
isomorphism $H^1(N,\F_2)\cong H^1(\Delta,\F_2)$ to show that
$\theta$ restricts to an automorphism of $\Delta$. Once we have
proved that the arithmetic endomorphisms are automorphisms,
we can apply Mochizuki's open Hom theorem.

\subsection{Restriction to the real place}\label{subsec:endo-setup}

Recall the two exact sequences in~\eqref{eq:geometrically-pro-two}.
Since $p_k\circ\theta=p_k$, we have
$\theta(\Delta)\subseteq\Delta$. Write $\theta_\Delta$ for
the restriction of $\theta$ to $\Delta$. For every homomorphism
$\varphi$ from $\Delta$ to a finite $2$-group, the composite
$\varphi\circ\theta_\Delta$ is again such a homomorphism.
Thus $\theta_\Delta(R_2)\subseteq\ker\varphi$. Taking the
intersection over all $\varphi$ gives
$\theta_\Delta(R_2)\subseteq R_2$. Hence $\theta$ induces a
unique endomorphism $\theta'$ of $\pi_1(X)'$ over $\Gk$ making
the following diagram commute.
\begin{equation}\label{eq:theta-quotient}
\begin{tikzcd}[column sep=3em, row sep=1.7em]
\pi_1(X) \arrow[r,two heads,"q_k"] \arrow[d,"\theta"'] &
\pi_1(X)' \arrow[d,"{\theta'}"] \\
\pi_1(X) \arrow[r,two heads,"q_k"'] & \pi_1(X)' .
\end{tikzcd}
\end{equation}

We now consider an arbitrary endomorphism $\theta'$ of
$\pi_1(X)'$ over $\Gk$. Since $p_k'\circ\theta'=p_k'$, it
preserves $N=\ker p_k'$. Write $\theta'_N$ for its restriction to $N$.
By Lemma~\ref{lem:base-change-fiber-product},
we may identify $\pi_1(X_{\R})'$ with
$\pi_1(X)'\times_{\Gk}G_{\R}$. The map
\[
\theta'_{\R}\colon \pi_1(X)'\times_{\Gk}G_{\R}
\longrightarrow \pi_1(X)'\times_{\Gk}G_{\R},
\qquad (u,\sigma)\longmapsto(\theta'(u),\sigma)
\]
is an endomorphism of this fiber product over $G_{\R}$.
The kernel of the second projection consists of the elements
$(u,\mathrm{id})$ with $u\in N$. Since
$\theta'_{\R}(u,\mathrm{id})=(\theta'_N(u),\mathrm{id})$,
we obtain the commutative diagram with exact rows
\[
\begin{tikzcd}[column sep=2em, row sep=1.7em]
1 \arrow[r] & N \arrow[r] \arrow[d,"\theta'_N"'] &
\pi_1(X_{\R})' \arrow[r,"{p_{\R}'}"] \arrow[d,"{\theta'_{\R}}"] &
G_{\R} \arrow[r] \arrow[d,equal] & 1 \\
1 \arrow[r] & N \arrow[r] &
\pi_1(X_{\R})' \arrow[r,"{p_{\R}'}"'] & G_{\R} \arrow[r] & 1.
\end{tikzcd}
\]
If $g$ is even, Proposition~\ref{prop:real-even-genus} implies
that $\theta'_N$ is an automorphism.

When $g$ is odd, the cup square of the orientation class vanishes
by Lemma~\ref{lem:real-cup}. We use instead the finite quotient
of Subsection~\ref{subsec:finite-witness}. By
Lemma~\ref{lem:real-pro-two-completion}, we may write~\eqref{eq:witness-ladder} as
\[
\begin{tikzcd}[column sep=1.8em, row sep=1.5em]
1 \arrow[r] & N \arrow[r] \arrow[d,two heads,"q_Q"'] &
\pi_1(X_{\R})' \arrow[r,"{p_{\R}'}"] \arrow[d,two heads,"q_E"] &
G_{\R} \arrow[r] \arrow[d,equal] & 1 \\
1 \arrow[r] & Q=N/R_4 \arrow[r] &
E=\pi_1(X_{\R})'/R_4 \arrow[r,"{\bar p_{\R}'}"'] & G_{\R} \arrow[r] & 1.
\end{tikzcd}
\]
Here $q_Q(v)=vR_4$, $q_E(u)=uR_4$ and
$\bar p_{\R}'(uR_4)=p_{\R}'(u)$. By
Proposition~\ref{prop:real-nonsplitting}, the bottom row does not
split for any $g\geq2$.

\begin{lemma}\label{lem:nilpotence-obstruction}
Suppose that $X_{\R}(\R)=\varnothing$. For every endomorphism
$\theta'$ of $\pi_1(X)'$ over $\Gk$, the map
$H_1(\theta'_N)\colon H_1(N,\F_2)\to H_1(N,\F_2)$ is not nilpotent.
\end{lemma}

\begin{proof}
By Lemma~\ref{lem:class-two-quotient}\textup{(1)}, $\theta'_N(R_4)\subseteq R_4$.
Thus $\theta'_{\R}$ induces the endomorphism
\[
\overline{\theta'_{\R}}\colon E\longrightarrow E,
\qquad uR_4\longmapsto\theta'_{\R}(u)R_4
\]
over $G_{\R}$. Write $\theta'_Q\colon Q\to Q$ for its restriction to $Q$.

Since every elementary abelian $2$-group is abelian of exponent
dividing $2$, Lemma~\ref{lem:class-two-quotient}\textup{(1)}
implies that every homomorphism from $N$ to a finite elementary
abelian $2$-group factors through $q_Q\colon N\to Q$. Thus, by
the universal property of the maximal elementary abelian
$2$-quotient, $q_Q$ induces an isomorphism
\[
H_1(q_Q)\colon H_1(N,\F_2)\xrightarrow{\sim} H_1(Q,\F_2).
\]
By Lemma~\ref{lem:class-two-quotient}\textup{(3)}, we have
$H_1(Q,\F_2)=Q/W(Q)$. Since $q_Q\circ\theta'_N=\theta'_Q\circ q_Q$,
the isomorphism $H_1(q_Q)$ identifies $H_1(\theta'_N)$ with
$H_1(\theta'_Q)$, the endomorphism of $Q/W(Q)$ induced by $\theta'_Q$.

Suppose that $H_1(\theta'_N)$ is nilpotent. Then for some $m\geq1$,
$(\theta'_Q)^m$ induces the zero map on $Q/W(Q)$. Thus $(\theta'_Q)^m(Q)\subseteq W(Q)$.
Since $W(Q)$ is central in $Q$ and has exponent dividing $2$,
for all $u,v\in Q$ we have
\[
(\theta'_Q)^m(u^2)=(\theta'_Q)^m(u)^2=1,\qquad
(\theta'_Q)^m([u,v])=[(\theta'_Q)^m(u),(\theta'_Q)^m(v)]=1.
\]
The squares and commutators generate $W(Q)$, so
$(\theta'_Q)^m(W(Q))=\{1\}$. Since $(\theta'_Q)^m(Q)\subseteq W(Q)$, it follows that
\[
(\theta'_Q)^{2m}(Q)=(\theta'_Q)^m\bigl((\theta'_Q)^m(Q)\bigr)
\subseteq (\theta'_Q)^m(W(Q))=\{1\}.
\]

Since $(\overline{\theta'_{\R}})^{2m}$ kills $Q=\ker\bar p_{\R}'$,
it factors through $\bar p_{\R}'$ via a homomorphism
$s\colon G_{\R}\to E$.
\[
\begin{tikzcd}[column sep=2.7em, row sep=1.6em]
E \arrow[rr,"{(\overline{\theta'_{\R}})^{2m}}"]
  \arrow[dr,two heads,"{\bar p_{\R}'}"'] & & E \\
& G_{\R} \arrow[ur,"s"'] &
\end{tikzcd}
\]
Since $\overline{\theta'_{\R}}$ is an endomorphism over $G_{\R}$, we have
\[
\bar p_{\R}'\circ s\circ\bar p_{\R}'
=\bar p_{\R}'\circ(\overline{\theta'_{\R}})^{2m}
=\bar p_{\R}'.
\]
Surjectivity of $\bar p_{\R}'$ gives
$\bar p_{\R}'\circ s=\mathrm{id}_{G_{\R}}$, contrary to
Proposition~\ref{prop:real-nonsplitting}.
\end{proof}

\subsection{The Jacobian in odd genus}\label{subsec:rosati}

Let $J=\operatorname{Pic}^0_{X/k}$ be the Jacobian of $X$. In this
subsection we suppose that $g$ is odd and that $J$ is simple
over $k$. In degree one the pullback is given by
\[
H^1(\theta'_N)\colon H^1(N,\F_2)\longrightarrow H^1(N,\F_2),
\qquad \chi\longmapsto\chi\circ\theta'_N.
\]
Under the identification $H^1(N,\F_2)=\Hom(H_1(N,\F_2),\F_2)$,
the pullback $H^1(\theta'_N)$ is dual to the map $H_1(\theta'_N)$
of Lemma~\ref{lem:nilpotence-obstruction}.

We shall show that $H^1(\theta'_N)$ is self-adjoint for the cup
product pairing. This will allow us to express $H^1(\theta'_N)^2$
in terms of the pullback $H^2(\theta'_N)$ on $H^2(N,\F_2)$.
We first use the real embedding of $k$ to determine the Rosati
involution on the endomorphisms of $J$ defined over $k$.

Recall that for an abelian variety $A$ over $k$ and a polarization
$\lambda\colon A\to A^\vee$ defined over $k$, the Rosati involution is
\[
\dagger\colon \End_k(A)\otimes_{\Z}\Q\longrightarrow
\End_k(A)\otimes_{\Z}\Q,\qquad
\phi\longmapsto \phi^\dagger=\lambda^{-1}\circ \phi^\vee\circ\lambda.
\]
Here $\phi^\vee$ is the dual of $\phi$, and $\lambda^{-1}$ lies in
$\Hom_k(A^\vee,A)\otimes_{\Z}\Q$ since $\lambda$ is an isogeny.
On the rational $2$-adic Tate module of $A$, $\phi^\dagger$ is the
adjoint of $\phi$ for the Weil pairing associated with $\lambda$
\cite[Chapter~I, \S14, p.~61]{MilneAVNotes}.

\begin{lemma}\label{lem:albert}
Let $A$ be an abelian variety over $k\subseteq\R$. Suppose that
$A$ is simple over $k$ and that its dimension $d$ is odd. Then
$D_A=\End_k(A)\otimes_{\Z}\Q$ is a number field. For every
polarization $\lambda\colon A\to A^\vee$ defined over $k$, the
associated Rosati involution satisfies $\phi^\dagger=\phi$
for all $\phi\in D_A$.
\end{lemma}

\begin{proof}
The image of a nonzero endomorphism of $A$ defined over $k$ is
a nonzero abelian subvariety defined over $k$. Since $A$ is
simple over $k$, this image is $A$ and the endomorphism is an
isogeny. Thus $D_A$ is a division algebra. The polarization
$\lambda\colon A\to A^\vee$ is defined over $k$, so
$\phi^\dagger=\lambda^{-1}\phi^\vee\lambda$ belongs to $D_A$ for every
$\phi\in D_A$.

Since $k$ is a subfield of $\R$, it follows from
\cite[Lemma~3.3, p.~69]{YuanZhangZhangGrossZagier} that
\[
\dim_{\Q}D_A\mid d.
\]
In particular, $\dim_{\Q}D_A$ is odd. Suppose that
$s=\phi-\phi^\dagger\ne0$ for some $\phi\in D_A$. The subalgebra
$L=\Q[s]$ is commutative and finite-dimensional over $\Q$.
Since $D_A$ is a division algebra, $L$ has no zero divisors.
Hence $L$ is a number field.
Since $s^\dagger=-s$, the involution preserves $L$. On the
commutative field $L$ it is an automorphism of order two.
Thus $L$ has degree two over its fixed field, so $[L:\Q]$ is
even. Left multiplication makes $D_A$ a left $L$-vector space. Restricting scalars from $L$ to $\Q$ gives
\[
\dim_{\Q}D_A=[L:\Q]\,\dim_L D_A.
\]
This contradicts the oddness of $\dim_{\Q}D_A$.

It follows that $\phi^\dagger=\phi$ for every $\phi\in D_A$.
Since the Rosati involution reverses products, $D_A$ is commutative
and hence a number field.
\end{proof}

To apply Lemma~\ref{lem:albert} to $J$, we briefly recall why its
canonical principal polarization is defined over $k$ even when
$X(k)=\varnothing$.

Choose $x_0\in X(\bar k)$. The theta divisor $\Theta_{x_0}$ on
$J_{\bar k}$ is the image of the morphism
\[
\operatorname{Sym}^{g-1} X_{\bar k}\longrightarrow J_{\bar k},
\qquad D\longmapsto [D-(g-1)x_0].
\]
It induces the canonical principal polarization
$\lambda_{\bar k}\colon J_{\bar k}\to (J^\vee)_{\bar k}$
\cite[Chapter~III, Theorem~6.6 and Summary~6.11]{MilneAVNotes}.
For each $\sigma\in\Gk$, the divisor
$\sigma(\Theta_{x_0})=\Theta_{\sigma x_0}$ is a translate of
$\Theta_{x_0}$. By the theorem of the square
\cite[Theorem~6.7 and Remark~6.8]{MilneAbelian}, these divisors
induce the same polarization. Thus $\lambda_{\bar k}$ is
$\Gk$-invariant and descends to a principal polarization
$\lambda\colon J\to J^\vee$ over $k$ \cite[Proposition~16.9]{MilneDescent}.

To study $H^1(\theta'_N)$ on $H^1(N,\F_2)$, we first lift it to a
$\Gk$-equivariant endomorphism of the Tate module of $J$.
This construction uses neither the parity of $g$ nor the
simplicity of $J$.

\begin{lemma}\label{lem:tate-module-pullback}
The Kummer sequence induces a canonical $\Gk$-equivariant
isomorphism
\[
\Hom(N,\Z_2(1))\xrightarrow{\ \sim\ }T_2J.
\]
Let $\theta'$ be an endomorphism of $\pi_1(X)'$ over $\Gk$
and let $\theta'_N$ be its restriction to $N$. Under this
isomorphism, precomposition with $\theta'_N$ induces an
endomorphism $B_{\theta'_N}\in\End_{\Z_2}(T_2J)^{\Gk}$.
Under the canonical identifications
\[
H^1(N,\F_2)\cong J[2](\bar k)\cong T_2J/2T_2J,
\]
the reduction of $B_{\theta'_N}$ modulo $2$ corresponds to
$H^1(\theta'_N)$.
\end{lemma}

\begin{proof}
For each $r\geq1$, write $\mu_{2^r}$ for the group of $2^r$-th
roots of unity in $\bar k$. We have natural $\Gk$-equivariant
isomorphisms
\begin{equation}\label{eq:kummer-characters}
\Hom(N,\mu_{2^r})\xrightarrow{\ \sim\ }
H^1_{\et}(X_{\bar k},\mu_{2^r})\xrightarrow{\ \sim\ }
J[2^r](\bar k).
\end{equation}
Indeed, $\mu_{2^r}$ is constant on $X_{\bar k}$, and every
character of $\Delta$ with values in $\mu_{2^r}$ factors
through $N$. This gives the first isomorphism. For the second,
the Kummer sequence identifies $H^1_{\et}(X_{\bar k},\mu_{2^r})$
with $\operatorname{Pic}(X_{\bar k})[2^r]$, since
$H^0(X_{\bar k},\mathbf G_m)=\bar k^\times$ is divisible.
Every torsion line bundle has degree zero, giving the second
isomorphism \cite[Tag~03RN]{Stacks}.

For each $r\geq1$, define
\[
B_{\theta'_N,r}\colon\Hom(N,\mu_{2^r})\longrightarrow\Hom(N,\mu_{2^r}),
\qquad \chi\longmapsto\chi\circ\theta'_N.
\]
We first show that $B_{\theta'_N,r}$ is $\Gk$-equivariant. For every
$\sigma\in\Gk$ and $\chi\in\Hom(N,\mu_{2^r})$, we must prove
\[
\sigma\bigl(B_{\theta'_N,r}(\chi)\bigr)=B_{\theta'_N,r}(\sigma\chi),
\qquad\text{or equivalently}\qquad
\sigma(\chi\circ\theta'_N)=(\sigma\chi)\circ\theta'_N.
\]
Choose a lift $u\in\pi_1(X)'$ of $\sigma$. The action on characters
is induced by conjugation on $N$ and the natural Galois action on
$\mu_{2^r}$. Explicitly, for $v\in N$ we have
\[
(\sigma\chi)(v)=\sigma\bigl(\chi(u^{-1}vu)\bigr).
\]
This expression is independent of the choice of $u$, since inner
automorphisms of $N$ fix every character. As $\theta'$ is an
endomorphism over $\Gk$, the element $\theta'(u)$ is also a lift
of $\sigma$. Thus
\[
\begin{aligned}
\bigl(\sigma B_{\theta'_N,r}(\chi)\bigr)(v)
&=\sigma\bigl(\chi(\theta'_N(u^{-1}vu))\bigr)\\
&=\sigma\bigl(\chi(\theta'(u)^{-1}\theta'_N(v)\theta'(u))\bigr)\\
&=(\sigma\chi)(\theta'_N(v))=B_{\theta'_N,r}(\sigma\chi)(v).
\end{aligned}
\]

We next pass to the inverse limit in~\eqref{eq:kummer-characters}.
The Kummer sequences on $X_{\bar k}$ fit into the commutative diagram
\[
\begin{tikzcd}[column sep=2.6em, row sep=2em]
1 \arrow[r] & \mu_{2^{r+1}} \arrow[r] \arrow[d,"(\cdot)^2"'] &
\mathbf G_m \arrow[r,"(\cdot)^{2^{r+1}}"] \arrow[d,"(\cdot)^2"'] &
\mathbf G_m \arrow[r] \arrow[d,"\mathrm{id}"] & 1 \\
1 \arrow[r] & \mu_{2^r} \arrow[r] &
\mathbf G_m \arrow[r,"(\cdot)^{2^r}"'] &
\mathbf G_m \arrow[r] & 1 .
\end{tikzcd}
\]
Under the canonical identification $\operatorname{Pic}(X_{\bar k})\cong H^1_{\et}(X_{\bar k},\mathbf G_m)$, the middle vertical map
induces $L\mapsto L^{\otimes 2}$. By functoriality, the isomorphisms
in~\eqref{eq:kummer-characters} fit into the commutative diagram
\[
\begin{tikzcd}[column sep=2.6em, row sep=2.4em]
\Hom(N,\mu_{2^{r+1}}) \arrow[r,"\sim"] \arrow[d,"\chi\mapsto\chi^2"'] &
H^1_{\et}(X_{\bar k},\mu_{2^{r+1}}) \arrow[r,"\sim"] \arrow[d,"{H^1_{\et}((\cdot)^2)}"] &
J[2^{r+1}](\bar k) \arrow[d,"{[2]}"] \\
\Hom(N,\mu_{2^r}) \arrow[r,"\sim"] &
H^1_{\et}(X_{\bar k},\mu_{2^r}) \arrow[r,"\sim"] &
J[2^r](\bar k) .
\end{tikzcd}
\]
Thus if $\chi$ corresponds to $x\in J[2^{r+1}](\bar k)$, then
$\chi^2$ corresponds to $2x\in J[2^r](\bar k)$.
Since $\Z_2(1)=\varprojlim_r\mu_{2^r}$, a continuous character
$N\to\Z_2(1)$ is equivalently a compatible family of continuous
characters $N\to\mu_{2^r}$. We therefore obtain natural
$\Gk$-equivariant isomorphisms
\[
\begin{aligned}
\Hom(N,\Z_2(1))
&\xrightarrow{\ \sim\ }\varprojlim_r\Hom(N,\mu_{2^r})\\
&\xrightarrow{\ \sim\ }\varprojlim_r J[2^r](\bar k)=T_2J.
\end{aligned}
\]
The maps $B_{\theta'_N,r}$ are compatible with the transition maps, since
\[
B_{\theta'_N,r+1}(\chi)^2=(\chi\circ\theta'_N)^2
=\chi^2\circ\theta'_N=B_{\theta'_N,r}(\chi^2).
\]
Thus $B_{\theta'_N}\coloneqq \varprojlim_r B_{\theta'_N,r}$ acts on $T_2J$ by
$B_{\theta'_N}(\chi)=\chi\circ\theta'_N$ under the preceding
identification.

Projection onto the first term of the inverse limit induces
$T_2J/2T_2J\xrightarrow{\sim}J[2](\bar k)$ and identifies the
reduction of $B_{\theta'_N}$ with $B_{\theta'_N,1}$. By~\eqref{eq:kummer-characters}
for $r=1$ and the canonical isomorphism $\mu_2\cong\F_2$, the map
$B_{\theta'_N,1}$ is precisely $H^1(\theta'_N)$ on $H^1(N,\F_2)$.
\end{proof}

We briefly recall some facts about the cohomology of curves that
we shall use in Proposition~\ref{prop:odd-genus} and
Lemma~\ref{lem:one-prime}.

Let $Y$ be a smooth proper connected curve of genus $h\geq1$
over $\bar k$. Since $Y$ is both a $K(\pi,1)$ scheme and a
pro-$2$ $K(\pi,1)$ scheme \cite[Proposition~A.4.1]{StixThesis},
the natural maps
\begin{equation}\label{eq:curve-cohomology}
H^i(\pi_1(Y)^{(2)},\F_2)\longrightarrow H^i(\pi_1(Y),\F_2)
\longrightarrow H^i_{\et}(Y,\F_2)
\end{equation}
are isomorphisms. The first map is inflation along
$\pi_1(Y)\twoheadrightarrow\pi_1(Y)^{(2)}$ and hence preserves
cup products. The second map is the direct limit of the edge maps
in the Hochschild--Serre spectral sequences for all connected
finite \'etale Galois covers of $Y$ (see
\cite[Theorem~14.9 and Remark~14.10]{MilneEtale} and
\cite[Appendix~A.2, p.~99]{StixThesis}). It preserves cup products
by the multiplicativity of the Hochschild--Serre spectral sequence
\cite[Proposition~6.2\textup{(c)}]{JannsenContinuous}.

We identify $\F_2$ with $\mu_2$ by $1\mapsto -1$.
By~\eqref{eq:curve-cohomology} and \cite[Proposition~14.2]{MilneEtale},
we have
\begin{equation}\label{eq:curve-dimensions}
\dim_{\F_2}H^1(\pi_1(Y),\F_2)=2h,\qquad
\dim_{\F_2}H^2(\pi_1(Y),\F_2)=1.
\end{equation}
Since $Y$ is proper, Poincar\'e duality \cite[Theorem~14.7]{MilneEtale}
shows that the cup product pairing on $H^1(\pi_1(Y),\F_2)$ is perfect.
By~\eqref{eq:curve-cohomology}, the same assertions hold for
$\pi_1(Y)^{(2)}$.

Now take $Y=X_{\bar k}$, so that $\pi_1(Y)=\Delta$ and
$\pi_1(Y)^{(2)}=N$. Let
\[
e_{\lambda,2}\colon J[2](\bar k)\times J[2](\bar k)\longrightarrow\mu_2
\]
be the Weil pairing associated with the canonical principal
polarization $\lambda$. We have the commutative diagram
\begin{equation}\label{eq:cup-weil}
\begin{tikzcd}[column sep=3em, row sep=2em]
H^1(N,\F_2)\times H^1(N,\F_2)
  \arrow[r,"\smile"] \arrow[d,"\sim"'] &
H^2(N,\F_2) \arrow[d,"\sim"] \\
H^1_{\et}(X_{\bar k},\mu_2)\times H^1_{\et}(X_{\bar k},\mu_2)
  \arrow[r,"\smile"] \arrow[d,"\sim"'] &
H^2_{\et}(X_{\bar k},\mu_2^{\otimes 2})
  \arrow[d,"\operatorname{tr}","\sim"'] \\
J[2](\bar k)\times J[2](\bar k)
  \arrow[r,"{e_{\lambda,2}}"'] & \mu_2 .
\end{tikzcd}
\end{equation}
The upper square commutes because the maps
in~\eqref{eq:curve-cohomology} preserve cup products.
The lower square identifies the cup product followed by the trace
with the Weil pairing via the Kummer isomorphism
in~\eqref{eq:kummer-characters} for $r=1$
\cite[Example~14.8]{MilneEtale}.

\begin{proposition}\label{prop:odd-genus}
Suppose that $X_{\R}(\R)=\varnothing$, that $g$ is odd and that
$J$ is simple over $k$. For every endomorphism $\theta'$ of
$\pi_1(X)'$ over $\Gk$, the pullback $H^1(\theta'_N)$ on $H^1(N,\F_2)$
satisfies $H^1(\theta'_N)^2=\mathrm{id}$. In particular, $\theta'_N$
is an automorphism of $N$.
\end{proposition}

\begin{proof}
\emph{Self-adjointness.}
Let $B_{\theta'_N}\in\End_{\Z_2}(T_2J)^{\Gk}$ be the endomorphism
of Lemma~\ref{lem:tate-module-pullback}.
Since $k$ is finitely generated over $\Q$, Faltings's theorem
and Tate's integral comparison
\cite[Lemma~3.2\textup{(1)} and the paragraph following it]{ZarhinCyclotomic}
give an isomorphism
\[
\End_k(J)\otimes_{\Z}\Z_2\xrightarrow{\ \sim\ }\End_{\Z_2}(T_2J)^{\Gk}.
\]
Thus $B_{\theta'_N}$ is a $\Z_2$-linear combination of the actions
of elements of $\End_k(J)$ on $T_2J$. Let
\[
e_\lambda\colon T_2J\times T_2J\longrightarrow\Z_2(1)
\]
be the Weil pairing associated with $\lambda$. Its reduction modulo $2$
is $e_{\lambda,2}$. For $a\in\End_k(J)$,
Lemma~\ref{lem:albert} gives $a^\dagger=a$, so $a^\dagger$ also
preserves $T_2J$. For $x,y\in T_2J$, the Rosati adjunction formula
on the rational Tate module \cite[Chapter~I, \S14, p.~61]{MilneAVNotes}
therefore gives the following equality in $\Z_2(1)$
\[
e_\lambda(ax,y)=e_\lambda(x,a^\dagger y)=e_\lambda(x,ay).
\]
Since $B_{\theta'_N}$ is a $\Z_2$-linear combination of
Rosati-symmetric endomorphisms of $J$, it is also self-adjoint
for $e_\lambda$. Thus
\begin{equation}\label{eq:weil-self-adjointness}
e_\lambda(B_{\theta'_N}x,y)=e_\lambda(x,B_{\theta'_N}y).
\end{equation}
Reducing~\eqref{eq:weil-self-adjointness} modulo $2$ and using
Lemma~\ref{lem:tate-module-pullback} and the commutative
diagram~\eqref{eq:cup-weil}, we obtain
\[
H^1(\theta'_N)x\smile y=x\smile H^1(\theta'_N)y
\]
for all $x,y\in H^1(N,\F_2)$. Thus $H^1(\theta'_N)$ is self-adjoint
for the cup product pairing.

\emph{The square of the pullback in degree one.}
For $x,y$ in $H^1(N,\F_2)$, consider the diagram
\[
\begin{tikzcd}[column sep=4.1em, row sep=4em]
H^1(N,\F_2)\times H^1(N,\F_2)
  \arrow[r,"H^1(\theta'_N)\times H^1(\theta'_N)"]
  \arrow[d,"\smile"',"{\substack{
    (x,y)\\
    \rotatebox[origin=c]{-90}{$\scriptstyle\mapsto$}\\
    x\smile y}}"] &[1.6em]
H^1(N,\F_2)\times H^1(N,\F_2)
  \arrow[d,"\smile"',"{\substack{
    (H^1(\theta'_N)x,H^1(\theta'_N)y)\\
    \rotatebox[origin=c]{-90}{$\scriptstyle\mapsto$}\\
    H^1(\theta'_N)x\smile H^1(\theta'_N)y}}"] &
H^1(N,\F_2)\times H^1(N,\F_2)
  \arrow[l,"H^1(\theta'_N)\times\mathrm{id}"']
  \arrow[d,"\mathrm{id}\times H^1(\theta'_N)"',"{\substack{
    (x,H^1(\theta'_N)y)\\
    \rotatebox[origin=c]{-90}{$\scriptstyle\mapsto$}\\
    (x,H^1(\theta'_N)^2y)}}"] \\
H^2(N,\F_2) \arrow[r,"H^2(\theta'_N)"'] &
H^2(N,\F_2) &
H^1(N,\F_2)\times H^1(N,\F_2) \arrow[l,"\smile"]
\end{tikzcd}
\]
The left square commutes by functoriality of the cup product
and the right square by self-adjointness of $H^1(\theta'_N)$.
Applying the left square to $(x,y)$ and the right square to
$(x,H^1(\theta'_N)y)$ gives
\[
H^2(\theta'_N)(x\smile y)
=H^1(\theta'_N)x\smile H^1(\theta'_N)y
=x\smile H^1(\theta'_N)^2y.
\]
If $H^2(\theta'_N)$ were zero on $H^2(N,\F_2)$, then
$x\smile H^1(\theta'_N)^2y=0$ for all $x,y\in H^1(N,\F_2)$.
Since the pairing is perfect, $H^1(\theta'_N)^2$ would be zero on
$H^1(N,\F_2)$. By duality, $H_1(\theta'_N)^2$ would then be zero
on $H_1(N,\F_2)$, contrary to Lemma~\ref{lem:nilpotence-obstruction}.
Since $H^2(N,\F_2)$ is one-dimensional over $\F_2$, it follows
that $H^2(\theta'_N)$ is the identity on $H^2(N,\F_2)$. Thus
$x\smile H^1(\theta'_N)^2y=x\smile y$ for all $x,y\in H^1(N,\F_2)$,
so the perfectness of the pairing gives
$H^1(\theta'_N)^2=\mathrm{id}$ on $H^1(N,\F_2)$.

We have shown that $H^1(\theta'_N)$ is bijective and that
$H^2(\theta'_N)$ is the identity. As in the proof of
Proposition~\ref{prop:real-even-genus}, it follows from
\cite[Proposition~1.6.15]{NSW} that $\theta'_N$ is an
automorphism of the pro-$2$ group $N$.
\end{proof}

\subsection{Rigidity on the geometric kernels}\label{subsec:upgrade}

For $g\geq2$, recall the notation of Subsection~\ref{subsec:endo-setup}.
Under the hypotheses of Theorem~\ref{thm:intro-rigidity}, $\theta_\Delta$
induces an automorphism $\theta'_N$ of the maximal pro-$2$ quotient $N$.
Via the inflation isomorphism in~\eqref{eq:curve-cohomology},
$H^1(\theta_\Delta)$ corresponds to $H^1(\theta'_N)$ and is therefore
an isomorphism. The next lemma then implies that $\theta_\Delta$
itself is an automorphism.

As in the proof of \cite[Lemma~8.2]{LuoWatanabeGenericPointed},
we argue by considering a finite \'etale cover corresponding to
a proper open subgroup containing the image. In that argument
one can choose a prime dividing the degree of the cover.
Here the prime is fixed and the degree may be odd. We use
instead the increase in genus on passing to the cover.

\begin{lemma}\label{lem:one-prime}
Let $f$ be an endomorphism of $\Delta$. If $H^1(f)$ is an
isomorphism on $H^1(\Delta,\F_2)$, then $f$ is an automorphism.
\end{lemma}

\begin{proof}
We apply~\eqref{eq:curve-cohomology}, \eqref{eq:curve-dimensions},
and Poincar\'e duality to $X_{\bar k}$ and its connected finite
\'etale covers.

By duality, we may choose $x,y\in H^1(\Delta,\F_2)$
such that $x\smile y\ne0$. Since $H^1(f)$ is surjective, we can
write $x=H^1(f)x'$ and $y=H^1(f)y'$. By naturality of the cup product,
\[
H^2(f)(x'\smile y')=H^1(f)x'\smile H^1(f)y'=x\smile y\ne0,
\]
so $H^2(f)$ is nonzero.

Suppose that $f(\Delta)$ is a proper subgroup of $\Delta$ and
choose $a\in\Delta\setminus f(\Delta)$. Since $f(\Delta)$ is compact,
it is closed in $\Delta$. Thus $\Delta\setminus f(\Delta)$ is an open
neighborhood of $a$. Since the cosets of open normal subgroups
form a basis for the topology of $\Delta$, there is an open normal
subgroup $V$ of $\Delta$ such that
\[
aV\cap f(\Delta)=\varnothing.
\]
Let $\rho_V\colon\Delta\twoheadrightarrow\Delta/V$ be the quotient
map. Then $\rho_V(a)\notin\rho_V(f(\Delta))$, since otherwise
there would be some $b\in f(\Delta)$ with $\rho_V(b)=\rho_V(a)$,
so that $b\in aV$. Thus
\[
U=\rho_V^{-1}\bigl(\rho_V(f(\Delta))\bigr)
\]
is a subgroup of $\Delta$ containing $f(\Delta)$. Since $a\notin U$,
we have $U\ne\Delta$. Moreover, $U$ is open because $\Delta/V$
is finite and discrete.

Let $Y_U\to X_{\bar k}$ be the connected finite \'etale cover
corresponding to $U$, of degree $d=[\Delta:U]$
\cite[Expos\'e~V, Proposition~5.3 and \S7]{SGA1}. Since the cover
is \'etale, the Riemann--Hurwitz formula \cite[Tag~0C1D]{Stacks} gives
\[
g(Y_U)=1+d(g-1).
\]

Since $f(\Delta)\subseteq U$, we may regard $f$ as a homomorphism
$f_U\colon\Delta\to U$. Write $j_U\colon U\hookrightarrow\Delta$
for the inclusion. We have the commutative diagram
\[
\begin{tikzcd}[column sep=2.2em, row sep=1.5em]
\Delta \arrow[rr,"f"] \arrow[dr,"f_U"'] & & \Delta \\
& U \arrow[ur,hook,"j_U"'] &
\end{tikzcd}
\]
and hence $H^2(f)=H^2(f_U)\circ H^2(j_U)$. Since $H^2(f)$ is
nonzero, the map
\[
H^2(f_U)\colon H^2(U,\F_2)\longrightarrow H^2(\Delta,\F_2)
\]
is nonzero and therefore injective, both spaces being
one-dimensional. For any $0\ne v\in H^1(U,\F_2)$, the perfect
pairing for $Y_U$ gives $u\in H^1(U,\F_2)$ with $v\smile u\ne0$.
Thus
\[
H^1(f_U)v\smile H^1(f_U)u=H^2(f_U)(v\smile u)\ne0.
\]
In particular, $H^1(f_U)v\ne0$. Hence $H^1(f_U)$ is injective.
This is impossible, since $d>1$ and $g\geq2$ give
\[
\dim_{\F_2}H^1(U,\F_2)=2+2d(g-1)>2g
=\dim_{\F_2}H^1(\Delta,\F_2).
\]

It follows that $f$ is surjective. Since $X_{\bar k}$ is proper
and connected, $\Delta$ is topologically finitely generated
\cite[Expos\'e~X, Theorem~2.9]{SGA1}. Thus $f$ is an automorphism
by \cite[Theorem~2.8]{LieblichOlsson}.
\end{proof}

\begin{remark}\label{rem:genus-one}
The hypothesis $g\geq2$ is essential in Lemma~\ref{lem:one-prime}.
For $g=1$ the group $\Delta$ is isomorphic to $\widehat{\Z}^2$.
Multiplication by $3$ induces the identity on
$H^1(\widehat{\Z}^2,\F_2)$, but its image in $\widehat{\Z}^2$
is the proper subgroup $3\widehat{\Z}^2$.
\end{remark}

\begin{proposition}\label{prop:kernel-rigidity}
Suppose that $X_{\R}(\R)=\varnothing$, and that $g$ is even or $J$
is simple over $k$. Then every endomorphism of $\pi_1(X)'$ over
$\Gk$ restricts to an automorphism of $N$, and every endomorphism
of $\pi_1(X)$ over $\Gk$ restricts to an automorphism of $\Delta$.
\end{proposition}

\begin{proof}
For an endomorphism $\theta'$ of $\pi_1(X)'$ over $\Gk$, the
assertion follows from Proposition~\ref{prop:real-even-genus}
after base change to $\R$ as in Subsection~\ref{subsec:endo-setup}
when $g$ is even, and from Proposition~\ref{prop:odd-genus}
when $g$ is odd.

Now let $\theta$ be an endomorphism of $\pi_1(X)$ over $\Gk$
and let $\theta'$ be the endomorphism of $\pi_1(X)'$ induced
by $\theta$. Restricting~\eqref{eq:theta-quotient} to $\Delta$
and taking first cohomology gives the commutative diagram
\[
\begin{tikzcd}[column sep=3em, row sep=1.8em]
H^1(N,\F_2) \arrow[r,"\sim"] \arrow[d,"H^1(\theta'_N)"'] &
H^1(\Delta,\F_2) \arrow[d,"H^1(\theta_\Delta)"] \\
H^1(N,\F_2) \arrow[r,"\sim"'] &
H^1(\Delta,\F_2).
\end{tikzcd}
\]
Here the horizontal maps are inflation, which is an isomorphism
since every character $\Delta\to\F_2$ factors through $N$.
The left vertical map is an isomorphism by the first assertion.
So $H^1(\theta_\Delta)$ is an isomorphism and
Lemma~\ref{lem:one-prime} shows that $\theta_\Delta$ is an
automorphism.
\end{proof}

\subsection{Arithmetic rigidity}\label{subsec:arithmetic-rigidity}

To complete the proof of Theorem~\ref{thm:intro-rigidity},
we use Mochizuki's open Hom theorem. Since $k$ is finitely
generated over $\Q$, it is sub-$2$-adic in the sense of
\cite[Definition~15.4(i)]{MochizukiLocal}. Indeed, let $\mathbf t$
be a transcendence basis of $k/\Q$. Since $k$ is finite over
$\Q(\mathbf t)$, the natural embedding
\[
\Q(\mathbf t)\hookrightarrow\Q_2(\mathbf t)
\]
extends to an embedding of $k$ into a finite extension of
$\Q_2(\mathbf t)$.

Write $\End_{\Gk}(\pi_1(X))$ for the set of endomorphisms of
$\pi_1(X)$ over $\Gk$. The group $\Delta$ acts on this set by
$\theta\mapsto c_\nu\circ\theta$, where $c_\nu$ denotes
conjugation by $\nu\in\Delta$. We denote the set of orbits
by $\End_{\Gk}(\pi_1(X))/\Delta$ and define
$\End_{\Gk}(\pi_1(X)')/N$ in the same way. If $\theta$ induces
$\theta'$ as in~\eqref{eq:theta-quotient}, then
$c_\nu\circ\theta$ induces $c_{\bar\nu}\circ\theta'$,
where $\bar\nu$ is the image of $\nu$ in $N$. Thus the map
$[\theta]\mapsto[\theta']$ is well defined.

For $a\in\Aut_k(X)$, recall from
Lemma~\ref{lem:kummer-functorial}\textup{(2)} that the
$\Delta$-orbit of $\alpha_a=c_\delta\circ a_*$ is independent
of the choice of the geometric path $\delta$ from $a(\bar x)$
to $\bar x$. Its image under $[\theta]\mapsto[\theta']$ is
$[\alpha_a']$.

\begin{proof}[Proof of Theorem~\ref{thm:intro-rigidity}]
(i) Consider either row of~\eqref{eq:geometrically-pro-two}.
Write $p$ for the projection to $\Gk$ and $\xi$ for the given
endomorphism of the middle term. Then $p\circ \xi=p$ and
$\xi$ restricts to an automorphism of $\ker p$ by
Proposition~\ref{prop:kernel-rigidity}.

If $\xi(x)=1$, then $p(x)=p(\xi(x))=1$, so $x\in\ker p$ and
hence $x=1$. For any $y$ in the middle term we have
$y\xi(y)^{-1}\in\ker p$. Choose $u\in\ker p$ such that
$\xi(u)=y\xi(y)^{-1}$. Then $\xi(u y)=y$. Thus $\xi$ is a
continuous bijection of a compact Hausdorff group onto itself,
hence a homeomorphism and therefore an automorphism of profinite groups.

(ii) Let $\Hom^{\mathrm{dom}}_k(X,X)$ denote the set of dominant
$k$-morphisms $X\to X$. We apply Mochizuki's open Hom theorem
\cite[Theorem~A]{MochizukiLocal} with $p=2$ and with $X$ as
both source and target. We take the constant projective
systems in that theorem. As observed above, $k$ is sub-$2$-adic.
The source is smooth over $k$,
and the target is hyperbolic since it is a smooth proper
geometrically connected curve of genus $g\geq2$. The
geometrically pro-$2$ group in the theorem is the quotient
of $\pi_1(X)$ by $\ker(\Delta\to N)$, which is $\pi_1(X)'$.
By~\textup{(i)}, every endomorphism over $\Gk$ of either
arithmetic group is open. Thus Mochizuki's theorem gives
bijections
\[
\Hom^{\mathrm{dom}}_k(X,X)\longrightarrow
\End_{\Gk}(\pi_1(X))/\Delta\longrightarrow
\End_{\Gk}(\pi_1(X)')/N .
\]

Since $g\geq2$ and $k$ has characteristic zero, the Riemann--Hurwitz
formula implies that every dominant $k$-morphism $X\to X$ is an
automorphism, so
\[
\Hom^{\mathrm{dom}}_k(X,X)=\Aut_k(X).
\]
By Lemma~\ref{lem:kummer-functorial}\textup{(2)}, the first
map sends $a$ to $[\alpha_a]$. We thus obtain the desired bijections
\begin{equation}\label{eq:rigidity-chain}
\Aut_k(X)\xrightarrow{\ a\mapsto[\alpha_a]\ }
\End_{\Gk}(\pi_1(X))/\Delta
\xrightarrow{\ [\theta]\mapsto[\theta']\ }
\End_{\Gk}(\pi_1(X)')/N.\qedhere
\end{equation}
\end{proof}

\section{Descent of sections over function fields of powers of curves}\label{sec:descent}

Fix $n\geq1$ and put $K_n=k(X^n)$. The curve $X_{K_n}$ is the
generic fiber of the constant family
\[
f_n:X\times_k X^n\longrightarrow X^n,\qquad (x,u)\longmapsto u.
\]
By descent from the generic point
\cite[Proposition~7.1]{LuoWatanabeGenericPointed}, we can study
sections over $K_n$ on the whole of $X^n$. The advantage is that
we can then restrict to the diagonal $X\to X^n$ and apply
Theorem~\ref{thm:intro-rigidity} over $k$.

Use the basepoint $\bar x^n=(\bar x,\ldots,\bar x)$ on $X^n$ and
choose an embedding $\bar k\hookrightarrow\bar K_n$ as in
Subsection~\ref{subsec:base-change}. Write
$j\colon X_{K_n}=X\times_k\operatorname{Spec}K_n\to X$ for the first
projection and
$p_{K_n}\colon\pi_1(X_{K_n},\bar x_{K_n})\to G_{K_n}$ for the
homomorphism induced by the second projection, where $\bar x_{K_n}$
is the basepoint induced by $\bar x$.

Recall that
$\eta_n:\operatorname{Spec}K_n\to X^n$ is the generic point.
Let $\bar\eta_n:\operatorname{Spec}\bar K_n\to X^n$ be the
geometric generic point above $\eta_n$. By the universal property of the
fiber product, the chosen embedding $\bar k\hookrightarrow\bar K_n$
and the geometric generic point $\bar\eta_n$ determine a lift of
$\bar\eta_n$ to $(X^n)_{\bar k}$, which we denote by the same symbol.

Choose an \'etale path $\gamma$ in $(X^n)_{\bar k}$ from
$\bar\eta_n$ to $\bar x^n$. Denoting its image in $X^n$ by the
same symbol, define $\varepsilon_n$ to be the composite
\[
\begin{tikzcd}[column sep=3em]
\varepsilon_n\colon G_{K_n} \arrow[r,two heads,"{(\eta_n)_*}"] &
\pi_1(X^n,\bar\eta_n) \arrow[r,"c_\gamma","\sim"'] &
\pi_1(X^n,\bar x^n),
\end{tikzcd}
\qquad c_\gamma(\sigma)=\gamma\sigma\gamma^{-1}.
\]
Since the geometric path $\gamma$ induces the identity on $\Gk$,
the homomorphism $\varepsilon_n$ is over $\Gk$.
It is surjective since $X^n$ is smooth and geometrically connected
over $k$, hence normal and integral \cite[Tag~0BQM]{Stacks}.
Changing the path conjugates $\varepsilon_n$ by an element of
$\Delta_n\coloneqq \pi_1((X^n)_{\bar k},\bar x^n)$.

Let $\rho_n:\pi_1(X^n)\twoheadrightarrow\pi_1(X^n)'$ be the quotient
by the kernel of $\Delta_n\to\Delta_n^{(2)}$, and put
$\varepsilon_n'=\rho_n\circ \varepsilon_n$. Thus $\pi_1(X^n)'$ still maps onto $\Gk$.
As in Subsection~\ref{subsec:section-classes}, the subscript $\Gk$
on $\Hom$ denotes compatibility with the projections to $\Gk$.
The geometric kernel of the target acts by conjugation on the
values of a homomorphism.

\begin{proposition}[Descent]\label{prop:descent}
There is a commutative diagram
\begin{equation}\label{eq:descent-bijections}
\begin{tikzcd}[column sep=4em, row sep=2.4em]
\Hom_{\Gk}(\pi_1(X^n),\pi_1(X))/\Delta
  \arrow[r,"\varepsilon_n^*","\sim"'] \arrow[d] &
\Hom_{\Gk}(G_{K_n},\pi_1(X))/\Delta
  \arrow[r,"\sim"] \arrow[d,"{q_k\circ(-)}"] &
\Sec_{K_n}(\Delta) \arrow[d] \\
\Hom_{\Gk}(\pi_1(X^n)',\pi_1(X)')/N
  \arrow[r,"{(\varepsilon_n')^*}","\sim"'] &
\Hom_{\Gk}(G_{K_n},\pi_1(X)')/N
  \arrow[r,"\sim"] &
\Sec_{K_n}(N).
\end{tikzcd}
\end{equation}
The horizontal maps in the left square are given by precomposition
with $\varepsilon_n$ and $\varepsilon_n'$, respectively. Those in the
right square are the inverses of the bijections in
Lemma~\ref{lem:sections-as-homs}\textup{(1)} and~\textup{(2)}.
The right vertical map is reduction~\eqref{eq:reduction-map}.
The left vertical map sends $[\tau]$ to $[\tau']$, where $\tau'$
is uniquely determined by $\tau'\circ\rho_n=q_k\circ\tau$.
\end{proposition}

\begin{proof}
The right square commutes by Lemma~\ref{lem:sections-as-homs}\textup{(3)}.
To prove that $\varepsilon_n^*$ and $(\varepsilon_n')^*$ are bijections,
we interpret both maps as restriction to the generic point.

The field $k$ is finitely generated over $\Q$, the base $X^n$
is a smooth integral $k$-variety, and $f_n$ is smooth and proper
with geometrically connected fibers of genus $g\geq2$. Thus
\cite[Proposition~7.1]{LuoWatanabeGenericPointed} gives a bijection
on geometric conjugacy classes of sections by restriction from
$X^n$ to $\operatorname{Spec}K_n$, both for the full fundamental
group sequence of $f_n$ and for its geometrically pro-$2$ quotient.

We begin with $\varepsilon_n^*$. Write $\Sec(f_n)$ for the set of
geometric conjugacy classes of sections of $(f_n)_*$. We claim
that $\varepsilon_n^*$ is the composite of the following three bijections
\[
\begin{tikzcd}[column sep=8.5em, row sep=2.6em]
\Hom_{\Gk}(\pi_1(X^n),\pi_1(X))/\Delta
  \arrow[r,"\text{graph construction}","\sim"'] &
\Sec(f_n)
  \arrow[d,"\text{restriction to the generic point}","\sim"'] \\
\Hom_{\Gk}(G_{K_n},\pi_1(X))/\Delta &
\Sec_{K_n}(\Delta).
  \arrow[l,"\text{Lemma~\ref{lem:sections-as-homs}(1)}","\sim"']
\end{tikzcd}
\]
The vertical arrow is the restriction bijection just described,
and the bottom arrow sends $[s]$ to $[j_*\circ s]$. It therefore
suffices to establish the graph bijection and compute the composite.

We begin by showing that the first projection $X\times_k X^n\to X$
and the second projection $f_n:X\times_k X^n\to X^n$ induce an isomorphism
\[
\pi_1(X\times_k X^n)\xrightarrow{\ \sim\ }
\pi_1(X)\times_{\Gk}\pi_1(X^n).
\]
Indeed, the projections give a commutative diagram with exact rows
\[
\begin{tikzcd}[column sep=1.5em, row sep=1.6em]
1 \arrow[r] &
\pi_1((X\times_k X^n)_{\bar k}) \arrow[r] \arrow[d,"\sim"'] &
\pi_1(X\times_k X^n) \arrow[r] \arrow[d] &
\Gk \arrow[r] \arrow[d,equal] & 1 \\
1 \arrow[r] &
\Delta\times\Delta_n \arrow[r] &
\pi_1(X)\times_{\Gk}\pi_1(X^n) \arrow[r] &
\Gk \arrow[r] & 1.
\end{tikzcd}
\]
Since $X_{\bar k}$ is proper, the left vertical map is an isomorphism
by the geometric K\"unneth formula
\cite[Expos\'e~X, Corollary~1.7]{SGA1}. The right vertical map is
the identity, so the middle vertical map is also an isomorphism.

Under this identification, $(f_n)_*$ is the second projection. Its sections
are therefore the graphs
\[
b\longmapsto(\tau(b),b),\qquad
\tau\in\Hom_{\Gk}(\pi_1(X^n),\pi_1(X)).
\]
For $\nu\in\Delta$, we have
\[
(\nu,1)(\tau(b),b)(\nu,1)^{-1}
=\bigl((c_\nu\circ\tau)(b),b\bigr).
\]
Thus two such sections are geometrically conjugate if and only if
the corresponding homomorphisms are conjugate by $\Delta$.
This proves that the graph construction gives a bijection.

We now compute the composite. Let $s$ be the section of $p_{K_n}$
obtained by restricting the graph of $\tau$ to the generic point.
We will show that $j_*\circ s=\tau\circ\varepsilon_n$.

The inclusion of the generic fiber fits into the cartesian square
\[
\begin{tikzcd}[column sep=5.2em, row sep=1.7em]
X_{K_n}=X\times_k\operatorname{Spec}K_n
  \arrow[r,"{\mathrm{id}_X\times\eta_n}"]
  \arrow[d,"{\operatorname{pr}_2}"'] &
X\times_k X^n \arrow[d,"f_n"] \\
\operatorname{Spec}K_n \arrow[r,"\eta_n"'] & X^n .
\end{tikzcd}
\]
Both vertical maps are second projections. Using the fiber-product
identifications above and changing the basepoint in the second factor
along $\gamma$, we obtain the commutative diagram
\[
\begin{tikzcd}[column sep=5em, row sep=2.1em]
\pi_1(X_{K_n},\bar x_{K_n})
  \arrow[r,"{(\mathrm{id}_X\times\eta_n)_*}"]
  \arrow[d,"{p_{K_n}}"'] &
\pi_1(X,\bar x)\times_{\Gk}\pi_1(X^n,\bar\eta_n)
  \arrow[r,"{\mathrm{id}\times c_\gamma}","\sim"']
  \arrow[d,"{(f_n)_*}"] &
\pi_1(X,\bar x)\times_{\Gk}\pi_1(X^n,\bar x^n)
  \arrow[d,"{(f_n)_*}"] \\
G_{K_n} \arrow[r,"{(\eta_n)_*}"'] &
\pi_1(X^n,\bar\eta_n) \arrow[r,"c_\gamma","\sim"'] &
\pi_1(X^n,\bar x^n).
\end{tikzcd}
\]
The first component of the upper composite is $j_*$, while the
commutativity of the outer rectangle shows that its second component
is $c_\gamma\circ(\eta_n)_*\circ p_{K_n}=\varepsilon_n\circ p_{K_n}$.
Thus, under the identification of Lemma~\ref{lem:base-change-fiber-product}
via $(j_*,p_{K_n})$, the inclusion of the generic fiber induces
\[
\begin{aligned}
\mathrm{id}_{\pi_1(X)}\times\varepsilon_n\colon
\pi_1(X_{K_n})=\pi_1(X)\times_{\Gk}G_{K_n}
&\longrightarrow \pi_1(X)\times_{\Gk}\pi_1(X^n),\\
(v,\sigma)&\longmapsto(v,\varepsilon_n(\sigma)).
\end{aligned}
\]
The image of $(v,\sigma)$ lies on the graph of $\tau$ precisely when
$v=\tau(\varepsilon_n(\sigma))$. Since $p_{K_n}$ is the second
projection, the restricted section is therefore given by
\[
s(\sigma)=(\tau(\varepsilon_n(\sigma)),\sigma).
\]
Since $j_*$ is the first projection, we obtain
\[
j_*\circ s=\tau\circ\varepsilon_n.
\]
Thus the composite sends $[\tau]$ to $[\tau\circ\varepsilon_n]$.
This proves that $\varepsilon_n^*$ is a bijection.

We next consider $(\varepsilon_n')^*$. To form the geometrically
pro-$2$ sequence of $f_n$, we replace
$\ker (f_n)_*=\Delta\times\{1\}$ by its maximal pro-$2$ quotient
$N\times\{1\}$. Dividing the total group by $R_2\times\{1\}$ gives
\[
\pi_1(X)'\times_{\Gk}\pi_1(X^n)\longrightarrow\pi_1(X^n).
\]
In particular, the base group is still $\pi_1(X^n)$. To account for
the passage from $\pi_1(X^n)$ to $\pi_1(X^n)'$, consider the diagram
\[
\begin{tikzcd}[column sep=6em, row sep=3.6em]
\Hom_{\Gk}(\pi_1(X^n)',\pi_1(X)')/N
  \arrow[r,"{(-)\circ\rho_n}","\sim"']
  \arrow[dr,"{(\varepsilon_n')^*}"'] &
\Hom_{\Gk}(\pi_1(X^n),\pi_1(X)')/N
  \arrow[d,"{(-)\circ\varepsilon_n}","\sim"'] \\
& \Hom_{\Gk}(G_{K_n},\pi_1(X)')/N.
\end{tikzcd}
\]
Since $\varepsilon_n'=\rho_n\circ\varepsilon_n$, the diagram commutes.
It therefore suffices to show that the horizontal and vertical maps
are bijections.

We first consider the vertical map. By the same graph construction
as above, geometric conjugacy classes of sections of the preceding
projection correspond bijectively to $N$-conjugacy classes of
homomorphisms $\zeta:\pi_1(X^n)\to\pi_1(X)'$ over $\Gk$.
As in the full profinite case, restriction of the graph of $\zeta$
to the generic point gives the section
\[
\sigma\longmapsto(\zeta(\varepsilon_n(\sigma)),\sigma).
\]
Thus restriction to the generic point followed by the bijection of
Lemma~\ref{lem:sections-as-homs}\textup{(2)} sends $[\zeta]$ to
$[\zeta\circ\varepsilon_n]$. This proves that the vertical map is
a bijection.

We now consider the horizontal map. Since $\zeta$ is over $\Gk$,
the composite $p_k'\circ\zeta$ is the natural projection
$\pi_1(X^n)\to\Gk$ with kernel $\Delta_n$. Thus
$\zeta(\Delta_n)\subseteq\ker p_k'=N$. As $N$ is pro-$2$, the
restriction of $\zeta$ to $\Delta_n$ factors through $\Delta_n^{(2)}$.
Consequently,
\[
\ker\rho_n=\ker(\Delta_n\to\Delta_n^{(2)})\subseteq\ker\zeta.
\]
Hence $\zeta=\tau'\circ\rho_n$ for a unique continuous homomorphism
$\tau':\pi_1(X^n)'\to\pi_1(X)'$ over $\Gk$. For $\nu\in N$, we have
\[
c_\nu\circ\zeta=(c_\nu\circ\tau')\circ\rho_n.
\]
Thus precomposition with $\rho_n$ is an $N$-equivariant bijection
and therefore induces a bijection on $N$-conjugacy classes. This
proves that the horizontal map, and hence $(\varepsilon_n')^*$,
is a bijection.

The same factorization also gives the left vertical map
in~\eqref{eq:descent-bijections}. Indeed, taking $\zeta=q_k\circ\tau$,
we obtain a unique homomorphism $\tau'$ over $\Gk$ satisfying
\[
\tau'\circ\rho_n=q_k\circ\tau.
\]
For $\nu\in\Delta$, we have
\[
q_k\circ c_\nu\circ\tau
=c_{q_k(\nu)}\circ q_k\circ\tau
=c_{q_k(\nu)}\circ\tau'\circ\rho_n.
\]
Since $q_k(\nu)\in N$, the uniqueness of the factorization implies
that the assignment $[\tau]\mapsto[\tau']$ is well defined. Finally,
\[
\tau'\circ\varepsilon_n'
=\tau'\circ\rho_n\circ\varepsilon_n
=q_k\circ\tau\circ\varepsilon_n,
\]
so the left square commutes.
\end{proof}

\section{Sections over products of a fixed curve}\label{sec:products}

We prove Theorem~\ref{thm:product}. We first determine the
$K_n$-rational points of $X$ by induction on $n$. For the section
classes, Proposition~\ref{prop:descent} allows us to work directly
over $X^n$ for each $n$. Restriction to the diagonal will give the
openness needed to apply Mochizuki's theorem.

\subsection{Rigidity of maps into $X$, and rational points}
\label{subsec:rigidity-maps}

In this subsection we do not assume that $X_{\R}(\R)=\varnothing$.
We show that every nonconstant $k$-morphism $X^n\to X$ is a
coordinate projection followed by a $k$-automorphism of $X$.
If $X(k)=\varnothing$, we also show that every $K_n$-rational
point of $X$ arises in this way. Both assertions
follow from the rigidity statement in Lemma~\ref{lem:product-rigidity}. The key observation is that the two
factors of a product of groups commute with one another, whereas
no open subgroup of $\Delta$ is abelian. For a product of compact
connected complex manifolds, Bharali and Biswas prove the corresponding
factorization for holomorphic maps to a compact Riemann surface of
genus at least two \cite[Proposition~1.4]{BharaliBiswasRigidity}.

For $n\geq1$ and $1\leq i\leq n$, recall that
$\eta_n^{(i)}=\operatorname{pr}_i\circ\eta_n\in X(K_n)$, where
$\operatorname{pr}_i:X^n\to X$ is the $i$-th projection and
$\eta_n$ is the generic point of $X^n$. Put $X^0=\operatorname{Spec}k$,
$K_0=k$, and $\eta_0=\mathrm{id}_{\operatorname{Spec}k}$.
For $n\geq0$ the projection $X^{n+1}\to X^n$ onto the first
$n$ factors has generic fiber $X_{K_n}$. Consequently,
\begin{equation}\label{eq:tower}
K_{n+1}=K_n(X_{K_n}).
\end{equation}
For $1\leq i\leq n$, extension of scalars from $K_n$ to $K_{n+1}$
sends $\eta_n^{(i)}$ to $\eta_{n+1}^{(i)}$.

Let $\xi:\operatorname{Spec}K_{n+1}\to X_{K_n}$ be the generic point
and $j:X_{K_n}\to X$ the projection. By \eqref{eq:tower}, the inclusion
of the generic fiber sends $\xi$ to $\eta_{n+1}$. Identifying
$X_{K_n}$ with $\operatorname{Spec}K_n\times_k X$, we obtain the
commutative diagram
\[
\begin{tikzcd}[column sep=4em, row sep=2em]
\operatorname{Spec}K_{n+1} \arrow[r,"\xi"] \arrow[d,equal] &
X_{K_n} \arrow[r,"j"] \arrow[d,"{\eta_n\times\mathrm{id}_X}"] &
X \arrow[d,equal] \\
\operatorname{Spec}K_{n+1} \arrow[r,"{\eta_{n+1}}"'] &
X^n\times_k X \arrow[r,"{\operatorname{pr}_{n+1}}"'] & X .
\end{tikzcd}
\]
In particular, $j\circ\xi=\operatorname{pr}_{n+1}\circ\eta_{n+1}
=\eta_{n+1}^{(n+1)}$.

Recall that $\bar X=X_{\bar k}$, so that $\pi_1(\bar X)\cong\Delta$
for every geometric basepoint. In the proof of
Lemma~\ref{lem:product-rigidity}, we shall use two facts about
\'etale fundamental groups and a consequence of the Riemann--Hurwitz
formula.

\begin{lemma}\label{lem:nonabelian-open}
\begin{enumerate}[label=\textup{(\arabic*)}]
\item No open subgroup of $\Delta$ is abelian.
\item Let $V$ be a smooth connected variety over $\bar k$, and let
$f:V\to \bar X$ be a nonconstant morphism. Then the image of
$f_*:\pi_1(V)\to\pi_1(\bar X)$ is open.
\item Let $F$ be a field extension of $k$. Then every nonconstant
$F$-morphism $X_F\to X_F$ is an automorphism.
\end{enumerate}
\end{lemma}

\begin{proof}
(1) By \cite[Corollary~4.2.8\textup{(1)}]{StixThesis}, the centralizer
in $\Delta$ of every open subgroup is trivial. Since $\Delta$ is
infinite, no open subgroup of $\Delta$ is abelian.

(2) Since $f$ is nonconstant and $\bar X$ is a curve, $f$ is dominant.
As $f$ is of finite type and $V$ and $\bar X$ are normal and connected,
the assertion follows from \cite[Lemma~4.2.10]{StixThesis}.

(3) Let $b:X_F\to X_F$ be a nonconstant $F$-morphism. Since $F$
has characteristic zero, the Riemann--Hurwitz formula gives
\[
2g-2\geq\deg(b)(2g-2).
\]
Since $g\geq2$, we have $\deg(b)=1$, so $b$ is an automorphism.
\end{proof}

To study morphisms $\bar X^n\to\bar X$, we single out one factor
and regard the product of the remaining factors as a parameter
space. The following lemma shows that if one member of a family
of endomorphisms of $\bar X$ is nonconstant, then all members of
the family coincide with the same automorphism.

\begin{lemma}[Rigidity]\label{lem:product-rigidity}
Let $V$ be a smooth connected variety over $\bar k$, and let
$m:V\times \bar X\to \bar X$ be a morphism such that $m(v_0,-):\bar X\to \bar X$ is
nonconstant for some $v_0\in V(\bar k)$. Then
$m=\varphi\circ\operatorname{pr}_{\bar X}$, where $\varphi=m(v_0,-)$ is
an automorphism of $\bar X$.
\end{lemma}

\begin{proof}
We first show that $m(-,x):V\to \bar X$ is constant for every
$x\in \bar X(\bar k)$. Suppose that $m(-,x_1)$ is nonconstant for some
$x_1$. Use the basepoint $(v_0,x_1)$ of $V\times \bar X$ and put
$z=m(v_0,x_1)$. Since $\bar X$ is proper over $\bar k$ and $V$ is
locally Noetherian, the projections induce an isomorphism
\begin{equation}\label{eq:product-pi1}
\pi_1(V\times \bar X,(v_0,x_1))\xrightarrow{\ \sim\ }
\pi_1(V,v_0)\times\pi_1(\bar X,x_1)
\end{equation}
\cite[Expos\'e~X, Corollary~1.7]{SGA1}. The inclusions
$i_1:V\to V\times \bar X$, $v\mapsto(v,x_1)$, and
$i_2:\bar X\to V\times \bar X$, $x\mapsto(v_0,x)$, preserve basepoints.
Under \eqref{eq:product-pi1}, for $\alpha\in\pi_1(V,v_0)$ and
$\delta\in\pi_1(\bar X,x_1)$, we have
\[
i_{1*}(\alpha)=(\alpha,1),\qquad
i_{2*}(\delta)=(1,\delta),
\]
since the composites of each inclusion with the two projections
are the identity and a constant map, in the appropriate order.
Composing with $m_*$ gives the commutative diagram
\[
\begin{tikzcd}[column sep=2.6em, row sep=2.2em]
\pi_1(V,v_0) \arrow[r,"i_{1*}"] \arrow[dr,"(m\circ i_1)_*"'] &
\pi_1(V,v_0)\times\pi_1(\bar X,x_1) \arrow[d,"m_*"] &
\pi_1(\bar X,x_1) \arrow[l,"i_{2*}"'] \arrow[dl,"(m\circ i_2)_*"] \\
& \pi_1(\bar X,z). &
\end{tikzcd}
\]
The morphisms $m\circ i_1=m(-,x_1)$ and $m\circ i_2=m(v_0,-)$ are
nonconstant, so by
Lemma~\ref{lem:nonabelian-open}\textup{(2)} the subgroups
\[
\Gamma_1=m_*\bigl(\pi_1(V,v_0)\times\{1\}\bigr),
\qquad
\Gamma_2=m_*\bigl(\{1\}\times\pi_1(\bar X,x_1)\bigr)
\]
of $\pi_1(\bar X,z)\cong\Delta$ are open. Every element of $\Gamma_1$
commutes with every element of $\Gamma_2$, because the two factors
of the product commute. Hence $\Gamma_1\cap\Gamma_2$ is an open
abelian subgroup, which contradicts
Lemma~\ref{lem:nonabelian-open}\textup{(1)}.

So $m(v,x)=m(v_0,x)=\varphi(x)$ for all $v\in V(\bar k)$ and
$x\in \bar X(\bar k)$. The morphisms $m$ and $\varphi\circ\operatorname{pr}_{\bar X}$
agree on $\bar k$-points of the reduced variety $V\times \bar X$, and
$\bar X$ is separated, so they are equal. Finally, $\varphi$ is a nonconstant
endomorphism of $\bar X$, hence an automorphism by
Lemma~\ref{lem:nonabelian-open}\textup{(3)} applied to $F=\bar k$.
\end{proof}

We now apply Lemma~\ref{lem:product-rigidity} to classify nonconstant
morphisms $X^n\to X$ and to show that every automorphism of $X_{K_n}$
over $K_n$ descends to $k$.

\begin{corollary}\label{cor:maps-from-products}
\begin{enumerate}[label=\textup{(\arabic*)}]
\item Every nonconstant $k$-morphism $m:X^n\to X$ is of the form
$a\circ\operatorname{pr}_j$ for a unique pair
$(j,a)\in\{1,\ldots,n\}\times\Aut_k(X)$.
\item For every $n\geq0$, base change is a bijection
$\Aut_k(X)\to\Aut_{K_n}(X_{K_n})$.
\end{enumerate}
\end{corollary}

\begin{proof}
(1) Consider $m_{\bar k}:\bar X^n\to \bar X$. If all the restrictions of
$m_{\bar k}$ obtained by fixing $n-1$ coordinates at $\bar k$-points
were constant, then changing one coordinate at a time would show
that $m_{\bar k}$ is constant on $\bar k$-points, hence constant.
So for some $j$, writing $V$ for the product of the other $n-1$
factors, we can choose $v_0\in V(\bar k)$ such that
$m_{\bar k}(v_0,-):\bar X\to\bar X$ is nonconstant.

For $n=1$, the morphism $m_{\bar k}$ is then an
automorphism by Lemma~\ref{lem:nonabelian-open}\textup{(3)}.
For $n\geq2$, we apply Lemma~\ref{lem:product-rigidity}. In both cases
$m_{\bar k}=\varphi\circ\operatorname{pr}_j$ with $\varphi$ an automorphism of
$\bar X$.

To see uniqueness, suppose that
$m_{\bar k}=\varphi\circ\operatorname{pr}_j=\psi\circ\operatorname{pr}_i$.
Restricting to the diagonal gives $\varphi=\psi$. If $i\ne j$, then
fixing all coordinates except the $j$-th gives a nonconstant morphism
on the left and a constant morphism on the right, a contradiction.
Thus $i=j$.

Since $m$ and $\operatorname{pr}_j$ are defined over $k$, for every
$\sigma\in\Gk$ we have
$m_{\bar k}=\sigma(m_{\bar k})=\sigma(\varphi)\circ\operatorname{pr}_j$.
Hence $\sigma(\varphi)=\varphi$ by uniqueness. Thus $\varphi$ descends to
an automorphism $a\in\Aut_k(X)$, so that $\varphi=a_{\bar k}$
and $m=a\circ\operatorname{pr}_j$.

(2) For $n=0$ there is nothing to prove; let $n\geq1$. Base change
is injective.

Let $\Psi\in\Aut_{K_n}(X_{K_n})$, and let $m_\Psi=j\circ\Psi$,
where $j:X_{K_n}\to X$ is the projection. Choose a dense affine
open $U\subseteq X^n$. Since $\operatorname{Spec}K_n$ is the inverse
limit of the nonempty principal open subsets of $U$, and $U\times X$
is of finite presentation over $U$, the $K_n$-morphism $\Psi$
descends to a $W$-morphism from $W\times X$ to itself for some
such open $W$ \cite[Tag~01ZM, part~(2)]{Stacks}.

Since this is a $W$-morphism, its first component is
$\operatorname{pr}_W$. Thus it is of the form $(\operatorname{pr}_W,m)$
for a unique morphism $m:W\times X\to X$.

\begin{samepage}
Since $W$ is a nonempty open subset of $X^n$, the generic point
$\eta_n$ factors through $W$. We denote the induced morphism
$\operatorname{Spec}K_n\to W$ by the same symbol.
With $X_{K_n}=\operatorname{Spec}K_n\times_k X$, we have the commutative diagram
\[
\begin{tikzcd}[column sep=5em, row sep=1.7em]
X_{K_n} \arrow[r,"\Psi"]
  \arrow[d,"{\eta_n\times\mathrm{id}_X}"'] &
X_{K_n} \arrow[r,"j"]
  \arrow[d,"{\eta_n\times\mathrm{id}_X}"] &
X \arrow[d,equal] \\
W\times X \arrow[r,"{(\operatorname{pr}_W,m)}"'] &
W\times X \arrow[r,"{\operatorname{pr}_X}"'] & X .
\end{tikzcd}
\]
The horizontal composites are $m_\Psi$ and $m$, respectively,
so $m\circ(\eta_n\times\mathrm{id}_X)=m_\Psi$.
\end{samepage}

Fix $x_0\in\bar X(\bar k)$. Suppose that for every $w\in W(\bar k)$,
the morphism $m_{\bar k}(w,-):\bar X\to\bar X$ is constant. Then
\[
m_{\bar k}(w,x)=m_{\bar k}(w,x_0)
\]
for all $w\in W(\bar k)$ and $x\in\bar X(\bar k)$.
Since $W_{\bar k}\times\bar X$ is reduced and $\bar X$ is separated,
this equality on $\bar k$-points gives the factorization
$m_{\bar k}=m_{\bar k}(-,x_0)\circ\operatorname{pr}_{W_{\bar k}}$.

We now base change this factorization along the embedding
$\bar k\hookrightarrow\bar K_n$ fixed in Section~\ref{sec:descent}.
Since $\bar\eta_n$ lies above $\eta_n$, we may regard it as a point
of $W(\bar K_n)$. By the diagram above, the restriction of
$m_{\bar K_n}$ to the fiber over $\bar\eta_n$ is the base change
$\Psi_{\bar K_n}\coloneqq \Psi\times_{K_n}\bar K_n$.
Thus for every $x\in X(\bar K_n)$ we have
\[
\Psi_{\bar K_n}(x)=m_{\bar K_n}(\bar\eta_n,x)
=m_{\bar K_n}(\bar\eta_n,x_0).
\]
This contradicts the fact that $\Psi_{\bar K_n}$ is an automorphism.

Thus $m_{\bar k}(w_0,-)$ is nonconstant for some $w_0\in W(\bar k)$.
Since $W_{\bar k}$ is smooth and connected, Lemma~\ref{lem:product-rigidity}
gives $m_{\bar k}=\varphi\circ\operatorname{pr}_{\bar X}$ for some
$\varphi\in\Aut_{\bar k}(\bar X)$. As in (1), $\varphi$ is invariant
under $\Gk$ and hence descends to an automorphism $a\in\Aut_k(X)$.
Thus $\varphi=a_{\bar k}$ and $m=a\circ\operatorname{pr}_X$, so that
\[
(\operatorname{pr}_W,m)=\mathrm{id}_W\times a.
\]
Restricting both sides to the generic fiber gives $\Psi=a_{K_n}$.
\end{proof}

We now apply Corollary~\ref{cor:maps-from-products} to determine
the $K_n$-rational points of $X$.

\begin{proposition}[Rational points]\label{prop:rational-points}
Suppose that $X(k)=\varnothing$. For every $n\geq1$, the map
\[
\{1,\ldots,n\}\times\Aut_k(X)\longrightarrow X(K_n),
\qquad (i,a)\longmapsto a(\eta_n^{(i)}),
\]
is a bijection.
\end{proposition}

\begin{proof}
\emph{Injectivity.} Suppose that
$a(\eta_n^{(i)})=b(\eta_n^{(j)})$.
By the definition of the coordinate points, we have
\[
a\circ\operatorname{pr}_i\circ\eta_n
=b\circ\operatorname{pr}_j\circ\eta_n.
\]
Thus the two morphisms $a\circ\operatorname{pr}_i$ and
$b\circ\operatorname{pr}_j$ agree at the generic point of $X^n$.
Since $X^n$ is integral and $X$ is separated, they are equal.
By the uniqueness in Corollary~\ref{cor:maps-from-products}\textup{(1)},
we have $i=j$ and $a=b$.

\emph{Surjectivity.} We show by induction on $n\geq0$ that every
point of $X(K_n)$ is of the form $a(\eta_n^{(i)})$ with $1\leq i\leq n$.
For $n=0$, the assertion holds by assumption.
Assume the claim for $n$, put $F=K_n$, and let $x\in X(K_{n+1})$.
Recall that $\xi:\operatorname{Spec}K_{n+1}\to X_F$ is the generic
point and $j:X_F\to X$ is the projection. By~\eqref{eq:tower}, we have
$K_{n+1}=F(X_F)$. The universal property of the fiber product
$X_F=X\times_k\operatorname{Spec}F$ gives a bijection
\[
X_F(K_{n+1})\xrightarrow{\ \sim\ }X(K_{n+1}),
\qquad \widetilde{x}\longmapsto j\circ\widetilde{x}.
\]
Thus $x$ determines a unique $F$-morphism
$\widetilde{x}:\operatorname{Spec}K_{n+1}\to X_F$ such that
$j\circ\widetilde{x}=x$.

\begin{samepage}
Since $X_F$ is a smooth proper curve, the rational map
$X_F\dashrightarrow X_F$ determined by $\widetilde{x}$ extends uniquely
to an $F$-morphism $\Phi:X_F\to X_F$ by the valuative criterion of
properness. We thus obtain the commutative diagram
\[
\begin{tikzcd}[column sep=4em, row sep=2.4em]
\operatorname{Spec}K_{n+1}
  \arrow[r,"\xi"] \arrow[d,"x"'] \arrow[dr,"{\widetilde{x}}"] &
X_F \arrow[d,"\Phi"] \\
X & X_F \arrow[l,"j"] .
\end{tikzcd}
\]
Since $\Phi\circ\xi=\widetilde{x}$ by construction, we have
$x=j\circ\widetilde{x}=j\circ\Phi\circ\xi$.
\end{samepage}

If $\Phi$ is nonconstant, it is an automorphism by
Lemma~\ref{lem:nonabelian-open}\textup{(3)}, so $\Phi=a_F$ with
$a\in\Aut_k(X)$ by
Corollary~\ref{cor:maps-from-products}\textup{(2)}.
As observed immediately after \eqref{eq:tower},
$j\circ\xi=\eta_{n+1}^{(n+1)}$.
Hence
\[
x=j\circ a_F\circ\xi
=a\circ j\circ\xi
=a(\eta_{n+1}^{(n+1)}).
\]

If $\Phi$ is constant, its image is a closed point $z$ of $X_F$, and
$\Phi$ factors through $\operatorname{Spec}\kappa(z)$ because $X_F$ is
reduced. Since $X_F$ is proper and geometrically integral over $F$,
taking global sections gives a homomorphism of $F$-algebras
\[
\kappa(z)\longrightarrow H^0(X_F,\mathcal O_{X_F})=F.
\]
This homomorphism is injective and restricts to the identity on $F$.
Hence $\kappa(z)=F$. We may therefore regard $z$ as a section
$z:\operatorname{Spec}F\to X_F$. Let
$\rho\colon\operatorname{Spec}K_{n+1}\to\operatorname{Spec}F$
be induced by the inclusion $F=K_n\hookrightarrow K_{n+1}$.
Since $\Phi$ is constant with value $z$, we have
\[
x=j\circ\Phi\circ\xi=j\circ z\circ\rho.
\]
Applying the induction hypothesis to $j\circ z\in X(K_n)$ gives
$j\circ z=a\circ\eta_n^{(i)}$ for some $a\in\Aut_k(X)$ and $1\leq i\leq n$.
Since $\rho$ is induced by the projection $X^{n+1}\to X^n$ forgetting
the last coordinate, we have $\eta_n^{(i)}\circ\rho=\eta_{n+1}^{(i)}$.
Hence
\[
x=j\circ z\circ\rho
=a\circ\eta_n^{(i)}\circ\rho
=a(\eta_{n+1}^{(i)}).\qedhere
\]
\end{proof}

\subsection{The classification of sections}\label{subsec:classification}

Having determined the $K_n$-rational points of $X$, we now turn
to the classification of section classes. By
Proposition~\ref{prop:descent}, it suffices to determine the
homomorphism classes in the left column of~\eqref{eq:descent-bijections}.
We first identify those corresponding to the rational points of
Proposition~\ref{prop:rational-points}. We then show that every
homomorphism occurring in the left column of~\eqref{eq:descent-bijections}
is surjective, which will allow us to apply Mochizuki's open Hom
theorem.

The projection $\operatorname{pr}_i$ takes $\bar x^n$ to $\bar x$.
Write $\operatorname{pr}_{i*}$ and $\operatorname{pr}_{i*}'$ for
the induced homomorphisms on the full and geometrically pro-$2$
fundamental groups. For $a\in\Aut_k(X)$, recall the automorphisms
$\alpha_a$ of $\pi_1(X)$ and $\alpha_a'$ of $\pi_1(X)'$ from
Lemma~\ref{lem:kummer-functorial}\textup{(2)}.

Recall from Subsection~\ref{subsec:point-to-section} that
$\kappa_{K_n}\colon X(K_n)\to\Sec_{K_n}(\Delta)$ sends a point $y$
to its section class $[t_y]$. Its composite with the reduction
map~\eqref{eq:reduction-map} is
$\kappa_{K_n}'\colon X(K_n)\to\Sec_{K_n}(N)$, which sends $y$
to $[q_k\circ t_y]$.

To identify these classes in~\eqref{eq:descent-bijections} for
$y=a(\eta_n^{(i)})$, we first express $t_{\eta_n^{(i)}}$
in terms of the homomorphism
$\varepsilon_n=c_\gamma\circ(\eta_n)_*\colon G_{K_n}\twoheadrightarrow
\pi_1(X^n,\bar x^n)$ of Section~\ref{sec:descent}. Here $\gamma$
is the chosen \'etale path in $(X^n)_{\bar k}$ from the geometric
generic point $\bar\eta_n$ to $\bar x^n$, and $c_\gamma$ denotes
change of basepoint along $\gamma$.

\begin{lemma}\label{lem:coordinate-classes}
Under the horizontal composites in~\eqref{eq:descent-bijections}, the classes
$[\alpha_a\circ\operatorname{pr}_{i*}]$ and
$[\alpha_a'\circ\operatorname{pr}_{i*}']$ correspond respectively to
$\kappa_{K_n}(a(\eta_n^{(i)}))$ and $\kappa_{K_n}'(a(\eta_n^{(i)}))$.
\end{lemma}

\begin{proof}
Projecting $\gamma$ to the $i$-th factor gives a geometric path
$\gamma_i$ from $\operatorname{pr}_i(\bar\eta_n)$ to $\bar x$.
With this choice of path, the homomorphism
$t_{\eta_n^{(i)}}\colon G_{K_n}\to\pi_1(X,\bar x)$
of Subsection~\ref{subsec:point-to-section} satisfies
\[
\begin{aligned}
t_{\eta_n^{(i)}}
&=c_{\gamma_i}\circ(\eta_n^{(i)})_*\\
&=c_{\gamma_i}\circ(\operatorname{pr}_i)_{*,\bar\eta_n}\circ(\eta_n)_*\\
&=\operatorname{pr}_{i*}\circ c_\gamma\circ(\eta_n)_*\\
&=\operatorname{pr}_{i*}\circ\varepsilon_n.
\end{aligned}
\]
Here the second equality follows from
$\eta_n^{(i)}=\operatorname{pr}_i\circ\eta_n$. The third follows
from the compatibility of change of basepoint with
$\operatorname{pr}_i$, where $(\operatorname{pr}_i)_{*,\bar\eta_n}$
and $\operatorname{pr}_{i*}$ denote the maps induced by the
projection at $\bar\eta_n$ and $\bar x^n$, respectively.

Identifying section classes with homomorphism classes as in
Lemma~\ref{lem:sections-as-homs}, we obtain from
Lemma~\ref{lem:kummer-functorial}\textup{(2)}
\begin{equation}\label{eq:coordinate-classes}
\begin{aligned}
\kappa_{K_n}(a(\eta_n^{(i)}))
  &=[\alpha_a\circ t_{\eta_n^{(i)}}]\\
  &=[\alpha_a\circ\operatorname{pr}_{i*}\circ\varepsilon_n],\\
\kappa_{K_n}'(a(\eta_n^{(i)}))
  &=[\alpha_a'\circ q_k\circ t_{\eta_n^{(i)}}]\\
  &=[\alpha_a'\circ\operatorname{pr}_{i*}'\circ\varepsilon_n'].
\end{aligned}
\end{equation}
The last equality follows from
$q_k\circ\operatorname{pr}_{i*}=\operatorname{pr}_{i*}'\circ\rho_n$
and $\varepsilon_n'=\rho_n\circ\varepsilon_n$.
The classes on the right are precisely the images of
$[\alpha_a\circ\operatorname{pr}_{i*}]$ and
$[\alpha_a'\circ\operatorname{pr}_{i*}']$ under $\varepsilon_n^*$
and $(\varepsilon_n')^*$, respectively. This proves the assertion.
\end{proof}

Proposition~\ref{prop:descent} imposes no openness condition on the
homomorphisms in the left column of~\eqref{eq:descent-bijections}.
To prove that they are open, we use the diagonal as in
\cite[Section~8.2, Lemma~8.4]{LuoWatanabeGenericPointed}. In our
setting the required rigidity on the diagonal follows from
Theorem~\ref{thm:intro-rigidity} over the ground field $k$.

\begin{lemma}\label{lem:open-from-products}
Suppose that $X_{\R}(\R)=\varnothing$ and that either $g$ is even
or $\Jac(X)$ is simple over $k$. For every $n\geq1$, each
homomorphism over $\Gk$ of either of the forms
\[
\tau:\pi_1(X^n)\longrightarrow\pi_1(X),\qquad
\tau':\pi_1(X^n)'\longrightarrow\pi_1(X)'
\]
is surjective.
\end{lemma}

\begin{proof}
The diagonal $d:X\to X^n$, $x\mapsto(x,\ldots,x)$, takes $\bar x$
to $\bar x^n$. It induces homomorphisms $d_*$ and $d_*'$ over $\Gk$.
Consider the composites
\[
\begin{tikzcd}[column sep=3em, row sep=1.4em]
\pi_1(X) \arrow[r,"d_*"] & \pi_1(X^n) \arrow[r,"\tau"] & \pi_1(X) \\
\pi_1(X)' \arrow[r,"{d_*'}"] & \pi_1(X^n)' \arrow[r,"{\tau'}"] & \pi_1(X)'.
\end{tikzcd}
\]
Each composite is an endomorphism over $\Gk$, hence an automorphism
by Theorem~\ref{thm:intro-rigidity}\textup{(i)}. Thus $\tau$ and
$\tau'$ are surjective.
\end{proof}

\begin{proof}[Proof of Theorem~\ref{thm:product}]
Fix $n\geq1$. By Corollary~\ref{cor:maps-from-products}\textup{(1)},
the map $(i,a)\mapsto a\circ\operatorname{pr}_i$ is a bijection
from $\{1,\ldots,n\}\times\Aut_k(X)$ onto the set
$\Hom_k^{\mathrm{dom}}(X^n,X)$ of dominant $k$-morphisms.
Evaluation at $\eta_n$ sends $a\circ\operatorname{pr}_i$ to $a(\eta_n^{(i)})$.
Since $X_{\R}(\R)=\varnothing$, we have $X(k)=\varnothing$.
Thus Proposition~\ref{prop:rational-points} shows that evaluation
at $\eta_n$ is a bijection onto $X(K_n)$. This proves the assertion
about the first map of the theorem.

To compare the remaining maps, consider the diagram
\begin{equation}\label{eq:product-classification}
\begin{tikzcd}[column sep=5em, row sep=2em]
\Hom_k^{\mathrm{dom}}(X^n,X)
  \arrow[r,"{\mathrm{ev}_{\eta_n}}","\sim"'] \arrow[d] &
X(K_n) \arrow[d,"{\kappa_{K_n}}"] \\
\Hom_{\Gk}(\pi_1(X^n),\pi_1(X))/\Delta
  \arrow[r,"\sim"] \arrow[d] &
\Sec_{K_n}(\Delta) \arrow[d] \\
\Hom_{\Gk}(\pi_1(X^n)',\pi_1(X)')/N
  \arrow[r,"\sim"] &
\Sec_{K_n}(N).
\end{tikzcd}
\end{equation}
The lower square is the outer rectangle of~\eqref{eq:descent-bijections}.
Its horizontal arrows are the composites along the two rows.
The upper left vertical map sends a morphism to the geometric conjugacy class of
its induced homomorphism. For $a\circ\operatorname{pr}_i$ this is
$[\alpha_a\circ\operatorname{pr}_{i*}]$, so the upper square
commutes by Lemma~\ref{lem:coordinate-classes}.

Both maps in the left column are bijections by Mochizuki's open
Hom theorem \cite[Theorem~A]{MochizukiLocal} with $p=2$. Indeed,
$k$ is sub-$2$-adic, as noted in Subsection~\ref{subsec:arithmetic-rigidity}.
The source $X^n$ is smooth and geometrically connected over $k$,
and the target $X$ is a hyperbolic curve.
By Lemma~\ref{lem:open-from-products},
every homomorphism in the two lower sets on the left is surjective.
Such a homomorphism is open, since a continuous surjection of
profinite groups is a quotient map and a quotient homomorphism
is open. Consequently, we have
\[
\begin{aligned}
\Hom^{\mathrm{open}}_{\Gk}(\pi_1(X^n),\pi_1(X))
&=\Hom_{\Gk}(\pi_1(X^n),\pi_1(X)),\\
\Hom^{\mathrm{open}}_{\Gk}(\pi_1(X^n)',\pi_1(X)')
&=\Hom_{\Gk}(\pi_1(X^n)',\pi_1(X)').
\end{aligned}
\]
Passing to the conjugacy classes under $\Delta$ and $N$,
respectively, we see that the two bijections in Mochizuki's
theorem are precisely the two vertical maps in the left column
of~\eqref{eq:product-classification}.
Since all three
horizontal maps are bijections, so are both maps in the right
column.
\end{proof}

\section{Examples and applications}\label{sec:applications}

We prove Theorems~\ref{thm:intro-examples} and
\ref{thm:intro-families}. The hyperelliptic curves in the first
application will also supply one of the fibers of the family
used in the second.

\subsection{Hyperelliptic curves in every genus}\label{subsec:hyperelliptic}

In this subsection, we give an explicit example of a curve $X_g$
over $\Q$ of each genus $g\geq2$ to which Theorem~\ref{thm:product}
applies. We shall use a result of Zarhin on the endomorphism rings
of hyperelliptic Jacobians to show that the Jacobian of $X_g$ is
geometrically simple and that the only nontrivial automorphism of
$X_g$ is its hyperelliptic involution.

For $g\geq2$, put $m=2g+2$ and consider the truncated exponential
polynomial
\[
e_m(x)=\sum_{j=0}^{m}\frac{x^j}{j!}.
\]
Put
\begin{equation}\label{eq:truncated-exp}
\widehat e_m(u)=u^me_m(1/u)=\sum_{j=0}^{m}\frac{u^{m-j}}{j!}.
\end{equation}
Let $X_g$ be the curve over $\Q$ obtained by gluing the two affine
curves
\[
U_1:\ y^2=-e_m(x)
\qquad\text{and}\qquad
U_2:\ v^2=-\widehat e_m(u)
\]
along the open subsets $x\neq0$ and $u\neq0$, respectively, via
\[
u=\frac1x,\qquad v=\frac{y}{x^{g+1}}.
\]
These identifications are compatible with the defining equations,
since
\[
v^2=\frac{y^2}{x^{2g+2}}=-u^me_m(1/u)=-\widehat e_m(u).
\]
Denote by $\iota$ the involution of $X_g$ given by
\[
(x,y)\longmapsto(x,-y)
\qquad\text{and}\qquad
(u,v)\longmapsto(u,-v)
\]
on $U_1$ and $U_2$, respectively. Let $J_g$ be the Jacobian of $X_g$.

We use the notation of Theorem~\ref{thm:product} with $k=\Q$ and $X=X_g$.
The following is a more precise version of Theorem~\ref{thm:intro-examples}.

\begin{theorem}\label{thm:hyperelliptic}
For each $g\geq2$, the following hold.
\begin{enumerate}[label=\textup{(\roman*)}]
\item The curve $X_g$ is smooth, proper, and geometrically connected
of genus $g$ over $\Q$, and $X_g(\R)=\varnothing$.
\item We have
\[
\End_{\bar{\Q}}(J_g)=\Z.
\]
In particular, $J_g$ is geometrically simple.
\item We have
\[
\Aut_{\Q}(X_g)=\Aut_{\bar{\Q}}(X_g)=\{1,\iota\}.
\]
\item For every $n\geq1$,
\[
X_g\bigl(\Q(X_g^n)\bigr)=
\{\eta_n^{(1)},\iota(\eta_n^{(1)}),\ldots,\eta_n^{(n)},\iota(\eta_n^{(n)})\}.
\]
These $2n$ points are distinct, and each of the sets
\[
\Sec_{\Q(X_g^n)}(\Delta)
\qquad\text{and}\qquad
\Sec_{\Q(X_g^n)}(N)
\]
consists of the $2n$ section classes associated to these points.
\end{enumerate}
\end{theorem}

\begin{proof}
(i) By a theorem of Schur \cite{Schur1930} (see also
\cite[p.~183]{Coleman}), the Galois group of $e_m$ over $\Q$ is
$A_m$ if $4\mid m$ and $S_m$ otherwise. In particular, $e_m$ is
irreducible and has $m$ distinct roots. Since
$e_m(0)=1$, the roots of $\widehat e_m$ are the reciprocals of
those of $e_m$ and are also distinct. It follows from the Jacobian
criterion that both $U_1$ and $U_2$ are smooth over $\Q$.

The projections onto the $x$- and $u$-coordinates glue to a morphism
\[
h:X_g\longrightarrow\mathbb P^1_{\Q}.
\]
Since the coordinate rings of $U_1$ and $U_2$ are free of rank two
over $\Q[x]$ and $\Q[u]$, respectively, $h$ is finite of degree
two. In particular, $X_g$ is proper over $\Q$.

Since $e_m$ has only simple roots, $-e_m(x)$ is not a square in
$\bar{\Q}(x)$. Thus the quadratic polynomial $y^2+e_m(x)$ is
irreducible in $\bar{\Q}(x)[y]$. Since it is monic in $y$, it is
primitive over $\bar{\Q}[x]$ and hence irreducible in
$\bar{\Q}[x,y]$ by Gauss's lemma. It follows that $U_1$ is
geometrically integral. The same argument applies to $U_2$, and
their intersection is nonempty.
Hence $X_g$ is geometrically integral.

Over $\bar{\Q}$, the morphism $h$ is ramified at the $m$ points
lying over the roots of $e_m$, each with ramification index two.
There is no ramification over infinity, since
\[
\widehat e_m(0)=\frac1{m!}\neq0.
\]
By the Riemann--Hurwitz formula \cite[Tag~0C1F]{Stacks}, we have
\[
2g(X_g)-2=2(-2)+m=2g-2.
\]
Thus $X_g$ has genus $g$.

We next show that $X_g(\R)=\varnothing$. First observe that
\[
e_m(x)>0\qquad\text{for all }x\in\R.
\]
This is clear for $x\geq0$. For $x<0$, Taylor's theorem gives
\[
e^x=e_m(x)+\frac{e^c}{(m+1)!}x^{m+1}
\]
for some $c\in(x,0)$. Since $m$ is even, the second term on the
right is negative. Consequently,
\[
e_m(x)>e^x>0.
\]
Since $e_m(x)>0$ for every $x\in\R$, the equation $y^2=-e_m(x)$
has no real solution. Thus $U_1(\R)=\varnothing$. The points of $X_g$
outside $U_1$ are given on $U_2$ by
\[
u=0,\qquad v^2=-\frac1{m!},
\]
so none of them is real. This proves (i).

(ii) Recall that Zarhin
\cite[Theorem~2.1]{ZarhinHyperellipticJacobians} proved that if
$f\in\Q[x]$ is an irreducible polynomial of degree $d\geq5$ with
Galois group $S_d$ or $A_d$, then the geometric endomorphism ring
of the Jacobian of the hyperelliptic curve $y^2=f(x)$ is $\Z$.

In \cite[Examples~2.2, part~(2)]{ZarhinHyperellipticJacobians}, Zarhin
applies this theorem to the curve $y^2=e_m(x)$ for $m\geq5$.
Over $\Q(i)$, the map $(x,y)\mapsto(x,iy)$ identifies this curve
with $X_g$ and hence identifies their Jacobians. Since
$m=2g+2\geq6$, we obtain
\[
\End_{\bar{\Q}}(J_g)=\Z.
\]

Suppose that $J_g$ has a nonzero proper abelian subvariety $A$
over $\bar{\Q}$. By Poincar\'e's complete reducibility theorem
\cite[Proposition~12.1]{MilneAbelian}, there exists an abelian
subvariety $B$ of $J_g$ such that the addition map
\[
\beta\colon A\times B\longrightarrow J_g,\qquad (a,b)\longmapsto a+b,
\]
is an isogeny and hence is invertible in the isogeny category.
Let $p$ be the endomorphism of $A\times B$ given by $p(a,b)=(a,0)$.
We have $p^2=p$, and $p$ is neither zero nor the identity since
both $A$ and $B$ are nonzero. Put
\[
e\coloneqq\beta\circ p\circ\beta^{-1}
\in\End_{\bar{\Q}}(J_g)\otimes_{\Z}\Q=\Q.
\]
Then $e^2=\beta\circ p^2\circ\beta^{-1}=e$, and $e$ is neither zero
nor the identity since $\beta^{-1}\circ e\circ\beta=p$.
Thus $\Q$ contains a nontrivial idempotent, a contradiction.
Hence $J_g$ is geometrically simple.

(iii) Put $C=X_g\otimes_{\Q}\bar{\Q}$ and $J=\Jac(C)$. We first
recall that the natural homomorphism
\[
\Aut_{\bar{\Q}}(C)\longrightarrow\Aut_{\bar{\Q}}(J),
\qquad \sigma\longmapsto(\sigma^{-1})^*,
\]
is injective, where the automorphisms on the right are
automorphisms of abelian varieties. Here $(\sigma^{-1})^*$ denotes
pullback of line bundles by $\sigma^{-1}$. Under the identification
$J(\bar{\Q})=\operatorname{Pic}^0(C)$, we have
\[
(\sigma^{-1})^*[Q-P]=[\sigma(Q)-\sigma(P)]
\]
for all $P,Q\in C(\bar{\Q})$. Since pullback is contravariant,
taking the inverse ensures that the assignment
$\sigma\mapsto(\sigma^{-1})^*$ is a group homomorphism.

To prove injectivity, fix a point $P\in C(\bar{\Q})$ and let
\[
j_P:C\longrightarrow J,\qquad Q\longmapsto[Q-P]
\]
be the corresponding Abel--Jacobi map. For each
$\sigma\in\Aut_{\bar{\Q}}(C)$, we have
\[
\begin{aligned}
j_P(\sigma(Q))&=[\sigma(Q)-P]\\
&=[\sigma(Q)-\sigma(P)]+[\sigma(P)-P]\\
&=(\sigma^{-1})^*j_P(Q)+j_P(\sigma(P)).
\end{aligned}
\]
Suppose that $(\sigma^{-1})^*=\operatorname{id}_J$.
Using Milne's notation for Torelli's theorem
\cite[Chapter~III, Theorem~12.1]{MilneAVNotes}, we take
$C'=C$, $P'=P$, and $\beta=\operatorname{id}_J$.
Then $f=f'=j_P$, and the two pairs
\[
(\alpha,c)=(\sigma,j_P(\sigma(P)))\quad\text{and}\quad
(\alpha,c)=(\operatorname{id}_C,0)
\]
satisfy the equality in part~\textup{(a)} with the positive sign, namely,
\[
j_P\circ\alpha=j_P+c.
\]
By the uniqueness assertion in part~\textup{(b)}, these two pairs
coincide. Hence $\sigma=\operatorname{id}_C$.

By (ii),
\[
\Aut_{\bar{\Q}}(J)=\End_{\bar{\Q}}(J)^\times=\{\pm1\}.
\]
It follows that $C$ has at most two automorphisms. Since the
identity and the hyperelliptic involution $\iota$ are distinct
and both are defined over $\Q$, we obtain
\[
\Aut_{\Q}(X_g)=\Aut_{\bar{\Q}}(X_g)=\{1,\iota\}.
\]

(iv) By (i) and (ii), the curve $X_g$ satisfies the hypotheses of
Theorem~\ref{thm:product}. Thus the maps
\[
\begin{aligned}
\{1,\ldots,n\}\times\Aut_{\Q}(X_g)
&\longrightarrow X_g\bigl(\Q(X_g^n)\bigr)\\
&\longrightarrow \Sec_{\Q(X_g^n)}(\Delta)\\
&\longrightarrow \Sec_{\Q(X_g^n)}(N)
\end{aligned}
\]
are bijections. The assertion follows from (iii), since the first
map sends $(i,a)$ to $a(\eta_n^{(i)})$.
\end{proof}

\subsection{Families through a prescribed pointed curve}
\label{subsec:pointed-families}

We now turn to the proof of Theorem~\ref{thm:intro-families}. Our
objective is to construct a family of $n$-pointed curves containing
a prescribed $n$-pointed curve as a fiber and whose generic fiber
has exactly $n$ rational points and exactly $n$ section classes of
each kind, all arising from the tautological sections.

The idea is to first construct a family of unpointed curves over
a curve and then pass to the relative $n$-fold fiber product. The
advantage of working with a family is that the hypotheses of
Theorem~\ref{thm:product} can be verified on different fibers.
In particular, although the prescribed curve has rational points,
we may use another fiber to obtain a real embedding of the function
field of the base for which the generic fiber has no real points.

Throughout this subsection, let $B$ be a smooth geometrically
integral curve over $k$, and let $f:\mathcal X\longrightarrow B$ be a smooth projective family of geometrically connected curves of
genus $g\geq2$. Put $F=k(B)$, and denote by $J_F$ the Jacobian of the generic fiber $\mathcal X_F$ of $f$.

We first recall an observation concerning real embeddings of
function fields that we shall use twice.

Let $V$ be a smooth geometrically integral variety over $k$ and
suppose that $V(\R)\neq\varnothing$. Since $k$ is finitely generated
over $\Q$, it is countable. Consequently, $V$ has only countably
many proper closed $k$-subvarieties. Indeed, on each member of a
finite affine open covering of $V$, a closed $k$-subvariety is
defined by finitely many equations in a countable coordinate ring.

Since $V_{\R}$ is smooth and integral, applying
\cite[Remark~3.5.76]{PoonenRationalPoints} to $V_{\R}$ and the
base changes of these subvarieties to $\R$, we see that every
nonempty open subset of $V(\R)$ in the Euclidean topology contains
a real point $v$ lying outside their union. The image of the
morphism $v:\operatorname{Spec}\R\longrightarrow V$ is therefore
the generic point of $V$, since otherwise its Zariski closure
would be a proper closed $k$-subvariety of $V$. Thus $v$ factors
through $\operatorname{Spec}k(V)$ and determines an embedding
$k(V)\hookrightarrow\R$ extending the given embedding
$k\hookrightarrow\R$.

\begin{lemma}\label{lem:family-real}
Suppose that there is a point $b_0\in B(\R)$ such that $\mathcal X_{b_0}(\R)=\varnothing$. Then there exists an embedding $F\hookrightarrow\R$ extending the
given embedding of $k$ for which $\mathcal X_F(\R)=\varnothing$. \end{lemma}

\begin{proof}
We first show that the fibers of $f$ over all real points in a
sufficiently small neighborhood of $b_0$ have no real points.

Since $f$ is projective, after replacing $B$ by an affine open
neighborhood of the image of $b_0$, we may choose a closed
immersion
\[
\mathcal X\hookrightarrow\mathbb P^N_k\times_k B
\]
over $B$. It induces a closed embedding
\[
\mathcal X(\R)\hookrightarrow\mathbb P^N(\R)\times B(\R)
\]
in the Euclidean topology. Since $\mathbb P^N(\R)$ is compact, the
projection onto the second factor is a closed map. It follows that
$f\bigl(\mathcal X(\R)\bigr)$ is closed in $B(\R)$.

By assumption, $b_0$ does not belong to this image. Thus
\[
W=B(\R)\smallsetminus f\bigl(\mathcal X(\R)\bigr)
\]
is an open neighborhood of $b_0$, and
$\mathcal X_w(\R)=\varnothing$ for all $w\in W$.

By the preceding observation, we may choose $w\in W$ whose image
in $B$ is the generic point. Denote by $\varepsilon:F\hookrightarrow\R$
the corresponding embedding. Since $\mathcal X_F$ is the generic fiber of
$f$, we have
\[
\mathcal X_w=\mathcal X\times_B\operatorname{Spec}\R
\cong\mathcal X_F\times_{F,\varepsilon}\operatorname{Spec}\R.
\]
The assertion follows.
\end{proof}

We next recall how the endomorphisms of the geometric generic
fiber of an abelian scheme specialize to those of a geometric
closed fiber.

\begin{lemma}\label{lem:family-end}
If the Jacobian of $\mathcal X_b$ is geometrically simple for some
closed point $b$ of $B$, then $J_F$ is geometrically simple.
\end{lemma}

\begin{proof}
Although \cite[Lemma~4.11]{LuoWatanabeMonodromy} is stated over
an algebraically closed field of positive characteristic, its proof
applies over $k$ as well. We briefly recall the argument. See also
\cite[Lemma~6.1.6]{CLV}.

Let
\[
\mathcal J=\operatorname{Pic}^0_{\mathcal X/B}\longrightarrow B
\]
be the relative Jacobian of $f$. Recall that $\mathcal J$ is
an abelian scheme and that its formation commutes with base change
\cite[Chapter~III, Theorem~8.1 and the discussion following it]{MilneAVNotes}.
In particular, its generic fiber is $J_F$, and its fiber at $b$
is the Jacobian $J_b$ of $\mathcal X_b$.

Suppose that $J_F$ is not geometrically simple. By Poincar\'e's
complete reducibility theorem \cite[Proposition~12.1]{MilneAbelian},
there exists a nontrivial idempotent
\[
e\in\End_{\bar F}(J_F)\otimes_{\Z}\Q
\]
as in the proof of Theorem~\ref{thm:hyperelliptic}\textup{(ii)}.
Choose an integer $r\geq1$ such that $re$ is an endomorphism of
$(J_F)_{\bar F}$, and choose a finite extension $F'/F$ over which
$re$ is defined.

Let $B'$ be the normalization of $B$ in $F'$, and choose a closed
point $b'$ of $B'$ lying over $b$. Put
$\mathcal J'=\mathcal J\times_B B'$. By finite presentation,
every endomorphism of $(J_F)_{F'}$ extends to a morphism of
$\mathcal J'$ over a dense open subset of $B'$. After shrinking
this open subset if necessary, the morphism respects the group law
and the zero section \cite[Tag~01ZM, parts~(2) and~(3)]{Stacks}. Since $B'$
is normal, this endomorphism extends uniquely to $\mathcal J'$
by \cite[Lemma~1]{Faltings1983}. Moreover, restriction to the
fiber at $b'$ induces an injection
\[
\End_{B'}(\mathcal J')\hookrightarrow
\End_{\kappa(b')}(\mathcal J'_{b'}).
\]
Indeed, by the rigidity lemma \cite[Proposition~20.1]{MilneAbelian},
an endomorphism whose restriction to this fiber is zero factors
through $B'$. Since it preserves the zero section, it is the zero
endomorphism.

Thus, tensoring with $\Q$, we obtain an injective homomorphism
of $\Q$-algebras
\[
\End_{F'}(J_F)\otimes_{\Z}\Q
\xrightarrow{\sim}
\End_{B'}(\mathcal J')\otimes_{\Z}\Q
\hookrightarrow
\End_{\kappa(b')}(\mathcal J'_{b'})\otimes_{\Z}\Q.
\]
The image of $e$ is a nontrivial idempotent. On the other hand, since
\[
\mathcal J'_{b'}\cong J_b\times_{\kappa(b)}\kappa(b')
\]
and $J_b$ is geometrically simple, the algebra on the right is a
division algebra, a contradiction.
\end{proof}

The corresponding assertion for automorphisms of curves follows
from the openness of the locus of curves with trivial geometric
automorphism group.

\begin{lemma}\label{lem:family-aut}
The locus
\[
B^\circ=\{b\in B:\Aut_{\overline{\kappa(b)}}(\mathcal X_{\bar b})=1\}
\]
is open in $B$. In particular, if some geometric fiber of $f$ has
trivial automorphism group, then $\Aut_{\bar F}(\mathcal X_{\bar F})=1$.
\end{lemma}

\begin{proof}
Since every smooth projective geometrically connected curve of
genus $g\geq 2$ is stable, the relative automorphism functor
of $\mathcal X$ over $B$ is represented by a scheme
\[
p:\mathcal I=\underline{\operatorname{Aut}}_B(\mathcal X)
\longrightarrow B
\]
that is finite and unramified over $B$ by
\cite[Theorem~1.11 and the preceding discussion]{DeligneMumford}.

Let $e:B\to\mathcal I$ be the identity section. Since $p$ is
unramified, $e$ is an open
immersion \cite[Tag~024T]{Stacks}. Thus $\mathcal I\smallsetminus e(B)$
is closed in $\mathcal I$. As $p$ is finite, its image is closed
in $B$.

A geometric fiber of $f$ has a nontrivial automorphism precisely
when the corresponding point of $B$ belongs to this image. Hence
\[
B^\circ=B\smallsetminus p\bigl(\mathcal I\smallsetminus e(B)\bigr)
\]
is open. If $B^\circ$ is nonempty, it contains the generic point
of $B$, since $B$ is integral. This proves the assertion.
\end{proof}

For $n\geq1$, put
\[
\mathcal X_B^n=
\underbrace{\mathcal X\times_B\cdots\times_B\mathcal X}_{n\text{ factors}},
\]
and denote by $\operatorname{pr}_i:\mathcal X_B^n\to\mathcal X$
the $i$-th projection. Consider the family obtained from $f$ by
base change along $\mathcal X_B^n\to B$:
\begin{equation}\label{eq:tautological-family}
\begin{tikzcd}[column sep=3em, row sep=1.6em]
\mathcal X\times_B\mathcal X_B^n \arrow[r] \arrow[d,"f_n"'] &
\mathcal X \arrow[d,"f"]\\
\mathcal X_B^n \arrow[r] & B.
\end{tikzcd}
\end{equation}
For each $1\leq i\leq n$, the projection $\operatorname{pr}_i$
determines a section
\[
s_i:\mathcal X_B^n\longrightarrow\mathcal X\times_B\mathcal X_B^n,
\qquad
(x_1,\ldots,x_n)\longmapsto(x_i;x_1,\ldots,x_n).
\]
We refer to these sections as the tautological sections of $f_n$.

The generic fiber of $\mathcal X_B^n\to B$ is $\mathcal X_F^n$. Thus
\[
K_n\coloneqq k(\mathcal X_B^n)=F(\mathcal X_F^n).
\]
Over the generic point of $B$, the family $f_n$ is the constant family
\[
\mathcal X_F\times_F\mathcal X_F^n\longrightarrow\mathcal X_F^n
\]
considered in Section~\ref{sec:descent}. In particular, its generic
fiber is $\mathcal X_{K_n}$. Let
$\eta_n:\operatorname{Spec}K_n\to\mathcal X_F^n$ be the generic point.
Since $s_i=(\operatorname{pr}_i,\mathrm{id})$, its restriction to the
generic point is the point
\[
\operatorname{pr}_i\circ\eta_n=\eta_n^{(i)}\in\mathcal X_F(K_n)
\]
of Subsection~\ref{subsec:rigidity-maps}.

We now apply Theorem~\ref{thm:product} to the curve
$\mathcal X_F$ over $F$. In the notation of Section~\ref{sec:fundamental-groups},
we have
\[
\Delta=\pi_1(\mathcal X_{\bar F})
\qquad\text{and}\qquad
N=\Delta^{(2)}.
\]

\begin{proposition}\label{prop:family-criterion}
Suppose that there exists a point $b_0\in B(\R)$ such that
$\mathcal X_{b_0}(\R)=\varnothing$. If $g$ is odd, suppose further
that the Jacobian of some closed fiber of $f$ is geometrically
simple. Then for every $n\geq1$, the maps
\[
\begin{aligned}
\{1,\ldots,n\}\times\Aut_F(\mathcal X_F)
&\longrightarrow \mathcal X_F(K_n)\\
&\longrightarrow\Sec_{K_n}(\Delta)\\
&\longrightarrow\Sec_{K_n}(N)
\end{aligned}
\]
of Theorem~\ref{thm:product} are bijections.

If, in addition, some geometric fiber of $f$ has trivial
automorphism group, then the only $K_n$-rational points of $\mathcal X_F$
are $\eta_n^{(1)},\ldots,\eta_n^{(n)}$. Their section classes are precisely the $n$ full and the $n$
geometrically pro-$2$ section classes of the generic fiber of
$f_n$.
\end{proposition}

\begin{proof}
By Lemma~\ref{lem:family-real}, there is an embedding
$F\hookrightarrow\R$ extending the given embedding of $k$ for
which $\mathcal X_F(\R)=\varnothing$. If $g$ is odd,
Lemma~\ref{lem:family-end} implies that $J_F$ is
geometrically simple and hence simple over $F$.

Since $F$ is finitely generated over $\Q$, all the hypotheses of
Theorem~\ref{thm:product} are satisfied. The asserted bijections
follow.

If some geometric fiber of $f$ has trivial automorphism group,
then $\Aut_F(\mathcal X_F)\subseteq\Aut_{\bar F}(\mathcal X_{\bar F})=1$ by Lemma~\ref{lem:family-aut}. The second assertion now follows
from the description of the first map.
\end{proof}

We next construct a family satisfying the hypotheses of
Proposition~\ref{prop:family-criterion} and containing a prescribed
curve as a fiber. For this purpose, we shall use the hyperelliptic
curve $X_g$ of Theorem~\ref{thm:hyperelliptic} to obtain both
a real fiber without real points and a fiber whose Jacobian is
geometrically simple.

Since $X_g$ has a nontrivial automorphism, we shall also need a
fiber with trivial geometric automorphism group. This is where
the assumption $g\geq3$ enters the construction.

The following is a more precise version of Theorem~\ref{thm:intro-families}.

\begin{theorem}\label{thm:pointed-family}
Let $k$ be a finitely generated extension of $\Q$ admitting an embedding into $\R$. Let $g\geq3$ and $n\geq1$. Let $(C;x_1,\ldots,x_n)$ be a smooth
projective geometrically connected curve of genus $g$ over $k$
with $n$ distinct $k$-rational points.

Then there exist a smooth geometrically integral curve $B$ over
$k$, a smooth projective family
\[
f:\mathcal X\longrightarrow B
\]
of geometrically connected curves of genus $g$, and a point
$c\in B(k)$ with $\mathcal X_c\cong C$, satisfying the following
properties.

Let $S\subset\mathcal X_B^n$ be the open subscheme parametrizing
$n$-tuples of pairwise distinct points, and let
\[
\mathcal Y=\mathcal X\times_B S\longrightarrow S
\]
be the restriction of \eqref{eq:tautological-family}, equipped
with its $n$ tautological sections.
\begin{enumerate}[label=\textup{(\roman*)}]
\item The variety $S$ is smooth and geometrically integral over
$k$ of dimension $n+1$. The point $s_0=(x_1,\ldots,x_n)$ belongs
to $S(k)$, and the fiber of $\mathcal Y\to S$ at $s_0$, together
with its marked points, is isomorphic to $(C;x_1,\ldots,x_n)$.
\item There is an embedding $k(B)\hookrightarrow\R$ extending
the given embedding of $k$ for which the generic fiber of $f$
has no real points.
\item The generic fiber of $\mathcal Y\to S$
has exactly $n$ rational points over $k(S)$, namely the points
determined by the tautological sections. Their section classes
are precisely its $n$ full and its $n$ geometrically pro-$2$
section classes.
\end{enumerate}
\end{theorem}

\begin{proof}
We first construct a family of unpointed curves over a smooth
curve $B$ containing the following three fibers:
\begin{enumerate}[label=\textup{(\arabic*)}]
\item the prescribed curve $C$,
\item the base change to $k$ of the curve $X_g$ of
Theorem~\ref{thm:hyperelliptic},
\item a curve with trivial geometric automorphism group.
\end{enumerate}
We then obtain the desired pointed family by restricting
\eqref{eq:tautological-family} to the complement of the pairwise
diagonals.

\emph{Construction of the parameter space.}
Let $H_{g/k}^{\mathrm{sm}}$ be the quasi-projective $k$-scheme
parametrizing tricanonically embedded smooth curves of genus $g$
in $\mathbb P_k^{5g-6}$, and let
\[
\mathcal U\longrightarrow H_{g/k}^{\mathrm{sm}}
\]
be the universal curve \cite[p.~78]{DeligneMumford}.
The scheme $H_{g/k}^{\mathrm{sm}}$ is the base change to $k$ of the
open locus of smooth curves in Deligne and Mumford's parameter space.
It is smooth over $k$ and has positive dimension
\cite[pp.~82--83]{DeligneMumford}. Since $k$ has
characteristic zero, its base change to $\bar k$ is irreducible,
as recalled in \cite[p.~93]{DeligneMumford}. Thus
$H_{g/k}^{\mathrm{sm}}$ is geometrically integral over $k$.

Choosing tricanonical embeddings of $C$ and $(X_g)_k$ over $k$,
we obtain points $h_C,h_X\in H_{g/k}^{\mathrm{sm}}(k)$ with
\[
\mathcal U_{h_C}\cong C,\qquad
\mathcal U_{h_X}\cong(X_g)_k.
\]

Let $H_{g/k}^\circ\subset H_{g/k}^{\mathrm{sm}}$ be the locus of curves with trivial
geometric automorphism group. The argument in the proof of
Lemma~\ref{lem:family-aut} shows that $H_{g/k}^\circ$ is open in $H_{g/k}^{\mathrm{sm}}$.
By \cite[Proposition~5.1]{HainRational}, the locus of curves with
nontrivial automorphisms in $\mathcal M_g$ has codimension at least
$g-2$. Since $g\geq3$, there exists a smooth curve of genus $g$
over $\bar k$ with trivial automorphism group. A tricanonical
embedding of such a curve determines a point
$\bar z\in H_{g/k}^\circ(\bar k)$. Since $\bar k/k$ is algebraic,
its image $z$ in $H_{g/k}^\circ$ is a closed point.

\emph{Construction of the curve $B$.}
Since $H_{g/k}^{\mathrm{sm}}$ is smooth,
quasi-projective and geometrically integral over $k$, the Bertini
theorem with prescribed points in the form stated in
\cite[Theorem~A.1, part~(4)]{ACMVParameter} gives a smooth integral curve
\[
B\subset H_{g/k}^{\mathrm{sm}}
\]
defined over $k$ and containing $h_C$, $h_X$ and $z$. Since
$h_C\in B(k)$, the curve $B$ is geometrically integral by
\cite[Tag~0CDW]{Stacks}.

Let $\mathcal X=\mathcal U\times_{H_{g/k}^{\mathrm{sm}}} B$, and denote by
$f:\mathcal X\to B$ the resulting family. By construction,
\[
\mathcal X_{h_C}\cong C,\qquad
\mathcal X_{h_X}\cong(X_g)_k,\qquad
\Aut_{\overline{\kappa(z)}}(\mathcal X_{\bar z})=1.
\]

\emph{The prescribed pointed fiber.}
Put $c=h_C$ and identify $\mathcal X_c$ with $C$. Consider the open
subscheme
\[
S=\mathcal X_B^n\smallsetminus
\bigcup_{1\leq i<j\leq n}\Delta_{ij},
\]
where $\Delta_{ij}$ denotes the relative diagonal along which
the $i$-th and $j$-th coordinates coincide.

Under the identification $\mathcal X_c\cong C$, the fiber $S_c$
is the complement of the pairwise diagonals in $C^n$. Since
$x_1,\ldots,x_n$ are distinct $k$-rational points of $C$, we have
\[
s_0=(x_1,\ldots,x_n)\in S_c(k)\subset S(k).
\]

The morphism $\mathcal X_B^n\to B$ is smooth of relative dimension
$n$ with geometrically integral fibers. Since $B$ is a smooth
geometrically integral curve over $k$, it follows that
$\mathcal X_B^n$, and hence its nonempty open subscheme $S$, is
smooth and geometrically integral over $k$ of dimension $n+1$.

Put $\mathcal Y=\mathcal X\times_B S$. Restricting
\eqref{eq:tautological-family} to $S$, we obtain the
cartesian diagram
\[
\begin{tikzcd}[column sep=3em, row sep=1.5em]
\mathcal Y \arrow[r] \arrow[d] & \mathcal X \arrow[d,"f"]\\
S \arrow[r] & B.
\end{tikzcd}
\]
The restrictions of $s_1,\ldots,s_n$ to $S$ are pairwise disjoint
sections of $\mathcal Y\to S$.

Since $s_0$ lies over $c$, we have
$\mathcal Y_{s_0}\cong\mathcal X_c\cong C$. Under these
identifications, the value of the $i$-th tautological section at
$s_0$ is $x_i$. This proves (i).

\emph{Rational points and section classes of the generic fiber.}
Put $F=k(B)$. Let $b_0\in B(\R)$ be the real point determined by
$h_X\in B(k)$. Since $\mathcal X_{b_0}\cong(X_g)_{\R}$,
Theorem~\ref{thm:hyperelliptic}\textup{(i)} gives
$\mathcal X_{b_0}(\R)=\varnothing$. Thus (ii) follows from
Lemma~\ref{lem:family-real}.

To prove (iii), we verify the remaining hypotheses of
Proposition~\ref{prop:family-criterion}. By
Theorem~\ref{thm:hyperelliptic}\textup{(ii)} and Chow's theorem
\cite[Theorem~3.19]{ConradChowTrace}, we have
\[
\End_{\bar k}\bigl(\Jac(\mathcal X_{h_X})\bigr)
\cong\End_{\bar k}\bigl(\Jac((X_g)_k)\bigr)
\cong\End_{\overline{\Q}}(J_g)=\Z.
\]
Here we have used the fact that extending the algebraically closed
ground field does not change the endomorphism ring of an abelian
variety. Thus the Jacobian of $\mathcal X_{h_X}$ is geometrically
simple.

Finally, the geometric fiber at $z$ has trivial automorphism
group. Proposition~\ref{prop:family-criterion} therefore applies
to $f$.

Since $S$ is a dense open subscheme of $\mathcal X_B^n$, we have
\[
k(S)=k(\mathcal X_B^n)=F(\mathcal X_F^n)=K_n.
\]
Thus $\mathcal Y_{K_n}\cong\mathcal X_{K_n}$.
Under this identification, the generic points of the $n$
tautological sections are precisely
\[
\eta_n^{(1)},\ldots,\eta_n^{(n)}\in \mathcal X_F(K_n).
\]
It follows from Proposition~\ref{prop:family-criterion} that these
are all the $K_n$-rational points of $\mathcal Y_{K_n}$ and that their
section classes are all its full and geometrically pro-$2$
section classes. This proves (iii).
\end{proof}

\begin{remark}
Since $s_0\in S(k)$, we have $S(\R)\ne\varnothing$. As $S$ is
smooth and geometrically integral over $k$, the observation
preceding Lemma~\ref{lem:family-real} shows that the given
embedding $k\hookrightarrow\R$ extends to $k(S)$. However, the
embedding $k(B)\hookrightarrow\R$ in
Theorem~\ref{thm:pointed-family}\textup{(ii)} cannot extend to
$k(S)$. Indeed, each tautological section would then give a real
point of the generic fiber of $f$.
\end{remark}

\bibliographystyle{abbrvnat}
\bibliography{references}

\end{document}